\documentclass[11pt,reqno]{amsart}
\usepackage{graphicx}
\usepackage{color}
\usepackage{amsmath,amssymb,amsthm,amsfonts}
\allowdisplaybreaks[2]
\usepackage{graphicx}
\usepackage{color}
\usepackage{multicol}
\usepackage[pagewise]{lineno}
\usepackage{enumitem}
\usepackage{hyperref} 
\hypersetup{
    colorlinks=true,
    linkcolor=blue,
    citecolor=red,
    urlcolor=blue
}
\usepackage[a4paper, textwidth=17cm, textheight=22.5cm, centering]{geometry}

\makeatletter

\newcommand{\Rmnum}[1]{\expandafter\@slowromancap\romannumeral #1@}
\makeatother

\newtheorem{thm}{Theorem}[section]

\newtheorem{lemma}[thm]{Lemma}

\newtheorem{theorem}[thm]{Theorem}

\usepackage[numbers,sort&compress]{natbib}
\usepackage{setspace}
\usepackage{ragged2e}
\justifying  
\makeatletter
\renewcommand{\l@section}{\@tocline{1}{0em}{0em}{0pt}{\bfseries}}
\renewcommand{\l@subsection}{\@tocline{2}{0em}{2.8em}{0pt}{}}
\makeatother
\usepackage{mathrsfs}
\makeatletter
\renewcommand{\@settitle}{%
  \begin{center}
    \baselineskip14pt\relax
    \bfseries
    \@title
  \end{center}
}
\makeatother
\usepackage{etoolbox}
\patchcmd{\section}{\scshape}{\upshape\bfseries}{}{}
\makeatletter
\patchcmd{\@seccntformat}{\protect\@secnumfont}{}{}{}
\patchcmd{\@setauthors}
  {\MakeUppercase{\authors}}
  {\authors}
  {}{}
\makeatother
\makeatletter
\patchcmd{\@maketitle}
  {\global\topskip42\p@\relax}
  {\global\topskip10\p@\relax}
  {}{}
\makeatother

\makeatletter
\patchcmd{\@maketitle}
  {\dimen@34\p@ \advance\dimen@-\baselineskip}
  {\dimen@0\p@}
  {}{\PackageError{manuscript}{Title spacing patch failed}{}}
\makeatother
\AtBeginEnvironment{thebibliography}{\interlinepenalty=10000\relax}
\begin{document}
\numberwithin{equation}{section}
\title[Asymptotic stability of stationary solutions]{Asymptotic stability of stationary solutions for 3D compressible viscoelastic flows under spherically symmetric perturbations}
\author{Yifeng Huang}
\address{
	School of Mathematics, South China University of Technology,
	Guangzhou, 510641, China} \email{mahyf@mail.scut.edu.cn}	

\author{Qingqing Liu}
\address{
	School of Mathematics, South China University of Technology,
	Guangzhou, 510641, China} \email{maqqliu@scut.edu.cn}

\author{Changjiang Zhu*}
\address{
	School of Mathematics, South China University of Technology,
	Guangzhou, 510641, China} \email{machjzhu@scut.edu.cn}

\thanks{$^*$Corresponding author: Changjiang Zhu}
\begin{abstract}
    We consider 3D compressible viscoelastic flows in the exterior of a ball and
    study the stability of stationary solutions under spherically symmetric perturbations. The pressure $P$
    is given by the ideal polytropic gas law $P(\rho)=a\rho^\gamma$, with $\gamma>1$. Under
    structural constraints relating the density and the deformation, we construct a unique positive
    spherically symmetric stationary solution for the prescribed far-field state and any given tangential
    deformation $G>0$ at the boundary, and establish spatial decay estimates for this stationary
    solution. For every $a>0$, we prove that solutions exist globally under small initial perturbations
    and converge to the stationary solution as time tends to infinity. The proof imposes no smallness
    condition on $|G-1|$ and thus allows stationary solutions of arbitrarily large amplitude.
\vspace{2ex}

\bigbreak \noindent \textbf{{AMS subject classifications (2020):}} 35B40, 35Q35, 76A10.
\end{abstract}
\maketitle
    \section{Introduction}
    \label{Introduction_sec}
    The mathematical theory of compressible viscoelastic flows has attracted considerable attention in
    recent years. In 3D, the motion of a compressible viscoelastic fluid is governed
    by the system
    \begin{equation}
        \label{3D_equation}
        \left\{\begin{array}{l}
            \partial_{t}\rho+\nabla \cdot\left(\rho  \mathbf{u}\right)=0,   \\
            \displaystyle	\rho \left(\partial_{t}\mathbf{u}+ \mathbf{u} \cdot\nabla
            \mathbf u\right)
            +\nabla P\left(\rho \right)-\mu \Delta\mathbf u
            -\left(\mu + \lambda\right)\nabla  \nabla \cdot \mathbf u
            =\nabla \cdot \left(\frac{\mathbf F \mathbf F^{T}}{\det\mathbf F}\right),   \\[1mm]
            \partial_{t} \mathbf F+\mathbf u\cdot \nabla \mathbf F=\nabla \mathbf u \mathbf F,
        \end{array}\right.
    \end{equation}
    where $\rho$ is the density, $\mathbf{u}$ is the 3D velocity field, and $\mathbf{F}$
    is the $3 \times 3$ deformation tensor. The pressure is given by
    $P(\rho)=a \rho^{\gamma},\ a>0,\ \gamma>1$, and the viscosity coefficients $\mu$ and $\lambda$
    satisfy the physical constraints
    $$\mu>0,  \quad 2\mu+3\lambda\geq 0.$$
    The expression $\nabla \cdot \left(\frac{\mathbf F \mathbf F^{T}}{\det\mathbf F}\right)$ denotes the
    vector $\left\{\partial_j\left(\frac{F_{ik} F_{jk}}{\det \mathbf{F}}\right)\right\}_{3}$, and
    $\nabla \mathbf u \mathbf F$ denotes the matrix $\left\{\partial_k u_i F_{kj}\right\}_{3\times 3}$.
    We use the summation convention for repeated Latin indices throughout.

    For fixed $r_1>0$, we consider the exterior domain
    $\Omega_{r_1}:=\left\{\left. x\in \mathbb{R} ^3 \right| \ |x|> r_1\right\}$,
    where we impose the no-slip boundary condition
    \begin{equation}
        \label{Boundary}
        \mathbf{u}|_{\partial \Omega_{r_1}}=\mathbf{0},
    \end{equation}
    and the initial data
    \begin{equation}
        \label{Initial}
        \left(\rho, \mathbf{u}, \mathbf{F}\right)|_{t=0}=\left(\rho_0, \mathbf{u}_0, \mathbf{F}_0\right).
    \end{equation}
    We study global well-posedness and the large-time behavior of solutions to the initial-boundary
    value problem \eqref{3D_equation}--\eqref{Initial}. Do solutions approach a stationary solution as
    time tends to infinity? Since no fluid enters or leaves through the boundary, we expect the fluid to
    come to rest as the viscous stresses vanish, with the elastic stress eventually balancing the
    pressure. If we denote this stationary solution by
    $\left(\bar{\rho}, \bar{\mathbf{u}}, \bar{\mathbf{F}}\right)$,
    then it should satisfy
    $$\bar{\mathbf{u}}=\mathbf{0}, \qquad -\nabla P\left(\bar{\rho}\right)+\nabla \cdot \left(\frac{\bar{\mathbf{F}}\bar{\mathbf{F}}^{T}}{\det \bar{\mathbf{F}}}\right)=\mathbf{0}.$$
    The constant equilibrium
    $\left(\bar{\rho}, \bar{\mathbf{u}}, \bar{\mathbf{F}}\right)=\left(1, \mathbf{0}, \mathbf{I}\right)$
    satisfies these conditions, and its asymptotic stability has been studied extensively.
    In addition to this constant equilibrium, system \eqref{3D_equation} also admits many spatially inhomogeneous stationary solutions.
    Are these solutions asymptotically stable as well? We answer this question affirmatively for a
    class of non-constant spherically symmetric stationary solutions subject to spherically symmetric
    initial perturbations. Following the derivation in \cite{Huang_Liu_Zhu2}, we set $r=|x|$ and write
$$\rho=\rho(r,  t), \qquad \mathbf{u}= u(r,  t) \frac{x}{r}, \qquad \mathbf{F} = f(r, t) \frac{x \, \otimes \, x}{r^2} + g(r, t) \left(\mathbf{I} - \frac{x \, \otimes \, x}{r^2}\right).$$
    Then system \eqref{3D_equation} reduces to the radial system
    \begin{equation}
        \label{Symmetric_equation}
        \left\{\begin{array}{l}
            \partial_t \rho +r^{-2}\partial_r \left(r^2 \rho u\right)=0,  \\[1mm]
            \rho\partial_t  u+\rho u\partial_r u+\partial_r \left(a\rho^{\gamma}-fg^{-2}\right)-2r^{-1}\left(fg^{-2}-f^{-1}\right)-\nu \partial_r\left[r^{-2}\partial_r \left(r^2 u\right)\right]=0,  \\[1mm]
            \partial_t f+u \partial_r f-f \partial_r u=0,  \\[1mm]
            \partial_t g+u\partial_r g-g ur^{-1}=0.
        \end{array}\right.
    \end{equation}
    Here $\nu=2\mu+\lambda$. The functions $f$ and $g$ denote the radial and tangential deformations,
    respectively. The tensor product $x \otimes x$ denotes the matrix
    $xx^{T}=\left\{x_i x_j\right\}_{3\times 3}$. For system \eqref{Symmetric_equation}, we impose the
    initial data
    \begin{equation}
        \label{Symmetric_initial}
        (\rho, u, f, g)(r, 0)=(\rho_0, u_0, f_0, g_0)(r)\to (1, 0, 1, 1), \quad r\to \infty,
    \end{equation}
    and the no-slip boundary condition
    \begin{equation}
        \label{Symmetric_boundary}
        u(r_1, t)=0.
    \end{equation}

    By Lemmas A.3 and A.4 in the appendix to \cite{Huang_Liu_Zhu2}, if the initial data satisfy the
    structural conditions
    \begin{equation}
        \label{In_structure}
        \rho_0 f_0 g_0^2=1, \quad g_0(r)=g_0(r_1)r\left[3g_0(r_1)^3\int_{r_1}^{r}\rho_0(s) s^2 \,\mathrm{d}s+r_1^3\right]^{-\frac{1}{3}},
    \end{equation}
    then the solution satisfies the structural constrains
    \begin{equation}
        \label{Structure}
        \rho f g^2=1, \quad g(r,t)=g_0(r_1)r\left[3g_0(r_1)^3\int_{r_1}^{r}\rho(s,t) s^2 \,\mathrm{d}s+r_1^3\right]^{-\frac{1}{3}},
    \end{equation}
    as well as the differential constrain
    \begin{equation}
        \label{Structure2}
        \partial_r g=r^{-1}\left(1-\rho g^3\right)g.
    \end{equation}
    These identities hold throughout the evolution. For convenience, we write $G\triangleq g_0(r_1)>0$.
    Our main result is as follows.
    \begin{theorem}
        \label{Theorem_stability}
        Fix $a>0$, $\gamma>1$, and $G>0$. Then the following assertions hold.
        \begin{enumerate}[label=\textnormal{(\roman*)},leftmargin=*]
        \item \textup{\textbf{Existence, uniqueness, and spatial decay of the stationary solution.}}
        The spherically symmetric system \eqref{Symmetric_equation} admits a unique smooth positive
        stationary solution $(\bar\rho,0,\bar f,\bar g)$ that satisfies the structural
        constrains \eqref{Structure} and the boundary condition \eqref{Symmetric_boundary} and has
        far-field state $\left(1,0,1,1\right)$.
        Moreover, there is a positive constant $C$ depending only on $a$, $\gamma$, $G$, and $r_1$ such
        that, for all $r\geq r_1$
        and $k=0,1,2$,
        \begin{equation}
            \label{Main_stationary_decay}
            \left|\partial_r^k(\bar\rho-1)(r)\right|\leq C r^{-6-k}, \qquad
            \left|\partial_r^k(\bar f-1)(r)\right|
            +\left|\partial_r^k(\bar g-1)(r)\right|\leq C r^{-3-k}.
        \end{equation}

        \item \textup{\textbf{Global existence and asymptotic stability under small perturbations.}}
        For each fixed $a>0$, there are positive constants $\varepsilon$ and $C$ depending only on $a$,
        $\gamma$, $\nu$, $G$, and $r_1$ with the following property.
        Suppose that the initial data $(\rho_0, u_0, f_0, g_0)$ satisfy the structural
        conditions \eqref{In_structure}, the compatibility condition $u_0(r_1)=0$, and the smallness
        condition
        \begin{equation}
            \label{Main_initial_smallness}
        \left\|r(\rho_0-\bar\rho,u_0)\right\|_{H^1}^2
        \leq\varepsilon^2.
        \end{equation}
        Then
        the initial-boundary value problem \eqref{Symmetric_equation}--\eqref{Symmetric_boundary}
        admits a unique global strong solution $(\rho,u,f,g)$. The quantities $\rho,f,g$ remain
        positive,
        and the structural constrains \eqref{Structure} hold throughout the evolution.

        Let $W=(\rho-\bar\rho,u,f-\bar f,g-\bar g)$ denote the perturbation.
        For every finite $T>0$, the solution satisfies
        \begin{equation}
            \label{Main_solution_class}
            rW\in C([0,T];H^1),\qquad
            r\partial_tW,\ r\partial_r^2u\in L^2(0,T;L^2),
        \end{equation}
        together with the uniform-in-time estimate
        \begin{equation}
            \label{Main_uniform_estimate}
            \begin{aligned}[b]
            &\sup_{t\geq 0}\|rW(t)\|_{H^1}^2+\int_0^\infty\left(\|W(t)\|^2+\|r\partial_rW(t)\|^2+\|r\partial_tW(t)\|^2+\|r\partial_r^2u(t)\|^2\right)\,\mathrm{d}t
            \\[1mm]\leq& C\left\|r(\rho_0-\bar\rho,u_0)\right\|_{H^1}^2.
            \end{aligned}
        \end{equation}
        Moreover, the solution converges to the stationary solution in the sense that
        \begin{equation}
            \label{Main_asymptotic_limit}
            \lim_{t\to\infty}\left\|rW(t)\right\|_{L^\infty}=0.
        \end{equation}
        \end{enumerate}
    \end{theorem}

    Before proving the theorem, we review the related work. For the Cauchy problem of
    system \eqref{3D_equation} near the constant equilibrium $(1, \mathbf{0}, \mathbf{I})$, Hu, Wang in \cite{Hu_Wang} and Qian, Zhang in \cite{Qian_Zhang} established global well-posedness in
    critical Besov spaces. Using dispersive estimates for the linearized system, Han and
    Zi in \cite{Han_Zi} extended global well-posedness to a class of data allowing large initial
    velocities. All these results require the initial density and deformation tensor to satisfy the
    structural conditions
    \begin{equation}
        \label{3D_structure}
        \rho_0 \det \mathbf{F}_0=1, \qquad \left(\mathbf{F}_{0}\right)_{lm}\partial_l \left(\mathbf{F}_0\right)_{ij}=\left(\mathbf{F}_{0}\right)_{lj}\partial_l \left(\mathbf{F}_0\right)_{im}.
    \end{equation}
    Global well-posedness was subsequently established in \cite{Zhu} and \cite{Huang_Liu_Zhu} for a
    class of initial data that do not satisfy these conditions.

    Building on these global well-posedness results, many authors have studied the large-time behavior
    of solutions near the constant equilibrium. Hu and Wu in \cite{Hu_Wu} proved that if the initial
    perturbation is sufficiently small in $H^2$ and belongs to $L^1$, then the solution satisfies the
    $L^p$ decay estimate
    $$\left\|(\rho-1,\mathbf{u},\mathbf{F}-\mathbf{I})(t)\right\|_{L^p}
    \leq C(1+t)^{-\frac{3}{2}+\frac{3}{2p}}, \quad 2\leq p\leq 6,$$
    and, under an additional low-frequency assumption, obtained a matching lower bound for $p=2$. Pan
    and Xu in \cite{Pan_Xu} established time decay estimates in a hybrid $L^2$--$L^p$ critical Besov
    framework that allows large initial velocities. Ishigaki in \cite{Ish} identified and analyzed the
    diffusion wave phenomenon for system \eqref{3D_equation} and proved that, for small initial data in
    $H^3\cap L^1$,
    $$
        \left\|(\rho-1,\mathbf{u},\mathbf{F}-\mathbf{I})(t)\right\|_{L^p}
        \leq C(1+t)^{-2+\frac{5}{2p}},\qquad 1<p\le\infty.
    $$
    For $p>2$, this estimate improves the decay rate in \cite{Hu_Wu}. Ishigaki in \cite{Ish2} subsequently
    extended the estimate to the endpoint $p=1$. Complementing these integral estimates,
    Bai and Zhang in \cite{Bai_Zhang} obtained pointwise estimates using Green's function analysis and
    Duhamel's principle. Their estimates describe two families of Huygens waves with distinct
    propagation speeds as well as the structure of the diffusion waves. Together, these results describe
    various aspects of the large-time behavior of solutions to system \eqref{3D_equation} near the
    constant equilibrium.

    For initial-boundary value problems, Qian in \cite{Qian} and Hu, Wang in \cite{Hu_Wang2} proved global
    existence for small perturbations of the constant equilibrium in $L^2$ and $L^p$ frameworks,
    respectively. Chen and Wu in \cite{Chen_Wu} further established exponential convergence in bounded
    domains. For the exterior domain problem considered in the present paper, Ishigaki and Kobayashi in \cite{Ish_Kob}
    derived local energy decay estimates for the linearized system around the constant equilibrium. Deng,
    Wang, and Yang in \cite{Deng_Wang_Yang} subsequently obtained optimal decay estimates in $L^2$ for the nonlinear system.

    Several studies have addressed the stability of non-constant stationary solutions of compressible
    viscoelastic flows. In an infinite layer, Ishigaki in \cite{Ish3} studied a parallel flow driven by an
    external force and proved global existence and exponential convergence for small perturbations of
    this stationary solution. Ishigaki and Ueda in \cite{Ish_Ueda} studied the stability of stationary
    solutions for the outflow problem on the half-line. The non-constant stationary solutions are
    sustained by the external force in the first problem and by the flow at the boundary in the second.
    In \cite{Huang_Liu_Zhu3}, we studied a different class of non-constant stationary solutions on the
    whole line, arising from a static balance between elastic stress and pressure. We proved global
    existence of classical solutions for large initial data and established asymptotic stability.
    In the present paper, we investigate the stability of stationary solutions arising from the same
    balance in 3D under spherical symmetry.

    Spherical symmetry is widely used to study multidimensional problems for the compressible
    Navier--Stokes equations. For global well-posedness under large spherically symmetric initial
    perturbations, we refer the reader to \cite{Nikolaev, Yashima, Yashima2, Jiang}, for instance. For flows in the
    exterior of a ball subject to a spherically symmetric external force,
    Nakamura et al. in \cite{Nakamura1} and \cite{Nakamura2} studied the asymptotic stability of spherically
    symmetric stationary solutions under large initial perturbations in the isentropic and non-isentropic cases,
    respectively. For the outflow problem without external forces, Huang and Nishibata proved the
    stability of spherically symmetric stationary solutions under large spherically symmetric initial
    perturbations in \cite{Huang_Nishibata2} and under small perturbations without spherical symmetry
    in \cite{Huang_Nishibata}. For the 3D spherically symmetric viscoelastic model \eqref{Symmetric_equation}
    considered here, we established global existence of classical solutions for large initial data
    in \cite{Huang_Liu_Zhu2}.

    The present work makes three main contributions.
    \begin{enumerate}[
            label=$\bullet$,
            leftmargin=*,
            labelsep=0.6em,
            itemsep=0.5em,
            topsep=0.3em]
        \item \textbf{Existence, uniqueness, and spatial decay of the stationary solution.}
        Two principal mechanisms give rise to non-constant stationary solutions of the Navier--Stokes equations.
        One is external forcing, and the other is inflow or outflow through the boundary. The stationary
        solutions studied here arise from a static balance between elastic stress and pressure, with
        neither external forcing nor flow through the boundary. Starting from the stationary
        equations \eqref{Stationary_equation}, we use the structural constrains \eqref{Structure} and the
        boundary condition
        to derive the first-order system of ordinary differential equations \eqref{ODE_equations}. By
        proving existence and uniqueness for this system, we show that for each fixed $g(r_1)=G>0$ there
        is a unique smooth positive stationary solution satisfying the prescribed boundary condition, far-field
        condition, and structural constrains. This stationary solution is non-constant whenever $G\neq1$. We also
        derive uniform positive lower and upper bounds and spatial decay estimates for the stationary solution.
        These estimates are essential to the proof of asymptotic stability.

        \item \textbf{Asymptotic stability of large-amplitude stationary solutions.}
        Theorem \ref{Theorem_stability} treats the cases $G>1$ and $0<G<1$ in a unified way, despite the
        different monotonicity properties of the corresponding non-constant stationary solutions. In particular,
        solutions with different initial data having the same value of $G$ can converge to the same
        stationary solution. The only smallness assumption concerns the weighted $H^1$ norm of the initial
        perturbation. We impose no smallness condition on $|G-1|$, so the amplitude of the stationary solution
        may be arbitrarily large. Consequently, the terms in the energy estimates that involve the
        non-constant stationary solution can no longer be treated as small, and we must exploit their
        structure. For example, the basic energy estimate contains a term $\mathcal I$ whose
        coefficients depend on the stationary solution. Its special structure allows us to write it
        exactly as the total time derivative
        $-\frac{\mathrm{d}}{\mathrm{d}t}\int r^2\rho\mathcal{H}_3\,\mathrm{d}r$ without assuming that
        the stationary solution has small amplitude (see \eqref{Reform_I2}).

        \item \textbf{Coercivity of the energy and dissipation near a non-constant stationary solution.}
        Writing $\mathcal I$ as a total time derivative leaves a further difficulty. Since
        $\mathcal{H}_3$ is non-positive, the positive definiteness of the relative entropy
        $\mathcal{H}_1$ associated with the pressure and of the relative elastic potential energy
        $\mathcal{H}_2$ associated with the elastic force does not guarantee that
        $\mathcal{H}_1+\mathcal{H}_2+\mathcal{H}_3$ is positive definite.
        This difficulty is the main distinction between our problem and earlier studies of the stability
        of non-constant stationary solutions for the Navier--Stokes equations and related fluid systems. To
        prove that the basic energy is positive definite, we use the structural identities to construct
        a correction term $r^2\rho \mathcal{H}_4$ that is a total spatial derivative and integrates to
        zero. The resulting energy density
        $\mathcal{H}=\mathcal{H}_1+\mathcal{H}_2+\mathcal{H}_3+\mathcal{H}_4$ satisfies a uniform
        pointwise coercivity estimate near the stationary solution. This pointwise coercivity implies the
        positive definiteness of the integrated basic energy. A similar difficulty arises in estimating
        the dissipation of the density and the deformation tensor, since the available estimates do not
        guarantee that the associated quadratic form is positive definite. We again restore coercivity
        by constructing a correction term $\Phi$ that is a total spatial derivative with zero integral.
        These two constructions lie at the heart of the proof and constitute the main innovation of this
        paper.
    \end{enumerate}

    The rest of the paper is organized as follows. In section \ref{Stationary_existence_sec}, we
    construct the spherically symmetric stationary solution, prove its uniqueness, and establish its spatial
    decay. In section \ref{Stability_sec}, we derive \textit{a priori} estimates for the perturbation and prove
    the asymptotic stability of the stationary solution. Appendix \ref{Sec_Appendix2} gives an auxiliary result
    used to construct the correction term $\Phi$ in subsection \ref{Dissipation_subsec}.

\section[Construction and properties of spherically symmetric stationary solutions]
    {Construction and properties of spherically symmetric stationary solutions}
    \label{Stationary_existence_sec}
    Fix $a>0$, $\gamma>1$, and $r_1>0$. The non-slip boundary condition \eqref{Symmetric_boundary} imply that the
    tangential deformation at the boundary remains constant at $G=g_0(r_1)$ throughout the evolution. In
    this section, we construct the corresponding spherically symmetric stationary solution for each fixed $G>0$
    and establish the uniform positive lower and upper bounds and spatial decay estimates needed below.

    In what follows, $U'$ denotes the derivative of $U$ with respect to the radial variable $r$. The
    stationary equations corresponding to \eqref{Symmetric_equation} can be written as
    \begin{equation}
        \label{Stationary_equation}
        \left\{\begin{aligned}
            &\left(r^2\bar\rho\bar u\right)'=0,\\[1mm]
            &\bar\rho\bar u\bar u'+\left(a\bar\rho^\gamma-\bar f\bar g^{-2}\right)'
                -2r^{-1}\left(\bar f\bar g^{-2}-\bar f^{-1}\right)
                -\nu\left[r^{-2}\left(r^2\bar u\right)'\right]'=0,\\[1mm]
            &\bar u\bar f'-\bar f\bar u'=0,\\[1mm]
            &\bar u\bar g'-r^{-1}\bar g\bar u=0.
        \end{aligned}\right.
    \end{equation}
    We have the following lemma about stationary equations \eqref{Stationary_equation}.
    \begin{lemma}
        \label{Existence_stationary_lemma}
        For each fixed $G>0$, the equations \eqref{Stationary_equation} admit a unique smooth
        stationary solution $(\bar\rho,\bar u,\bar f,\bar g)$ on $[r_1,\infty)$ with $\bar u=0$ and with
        $\bar\rho$, $\bar f$, and $\bar g$ all positive, satisfying the boundary and far-field
        conditions
        \begin{equation}
            \label{Stationary_boundary}
            \bar u(r_1)=0,\qquad \bar g(r_1)=G,\qquad
            \lim_{r\to\infty}(\bar\rho,\bar u,\bar f,\bar g)(r)=(1,0,1,1),
        \end{equation}
        and the structural constrains
        \begin{equation}
            \label{Stationary_structure}
            \bar\rho\bar f\bar g^2=1,\qquad
            \bar g(r)=Gr\left[3G^3\int_{r_1}^r\bar\rho(s)s^2\,\mathrm{d}s+r_1^3\right]^{-\frac{1}{3}}.
        \end{equation}
        Moreover, the following assertions hold for all $r\geq r_1$.
        \begin{enumerate}[label=\textup{(\roman*)},leftmargin=*]
            \item If $G>1$, then $\bar\rho'<0$, $\bar g'<0$, $\left(\bar\rho^{-1}\bar g^{-3}\right)'>0$,
            and
            $$
                1<\bar g\leq G,\qquad
                1<\bar\rho<\left(1+\frac{2}{a}\right)^{\frac{1}{\gamma}},\qquad
                \left(1+\frac{2}{a}\right)^{-\frac{1}{\gamma}}G^{-3}<\bar\rho^{-1}\bar g^{-3}<1.
            $$
            \item If $0<G<1$, then $\bar\rho'<0$, $\bar g'>0$,
            $\left(\bar\rho^{-1}\bar g^{-3}\right)'<0$, and
            $$
                G\leq\bar g<1,\qquad
                1<\bar\rho\leq\bar\rho(r_1)<G^{-3},\qquad
                1<\bar\rho^{-1}\bar g^{-3}<G^{-3}.
            $$
            \item If $G=1$, then $(\bar\rho,\bar f,\bar g)=(1,1,1)$.
            \item For every $G>0$, there exists a constant $C>0$ depending only on $a$, $\gamma$, $G$,
            and $r_1$ such that, for all $r\geq r_1$ and $k=0,1,2$,
            \begin{equation}
                \label{Stationary_spatial_decay}
                \left|\partial_r^k(\bar\rho-1)\right|\leq Cr^{-6-k},\qquad
                \left|\partial_r^k(\bar f-1)\right|+\left|\partial_r^k(\bar g-1)\right|\leq Cr^{-3-k}.
            \end{equation}
        \end{enumerate}
    \end{lemma}

    \begin{proof}
        \textit{Step 1. Reduction of the stationary equations.}
        Since $\left(r^2\bar\rho\bar u\right)'=0$, the quantity $r^2\bar\rho\bar u$ is constant. The
        boundary condition $\bar u(r_1)=0$ yields $r^2\bar\rho\bar u=0$. As $\bar\rho>0$, we obtain
        $\bar u=0$. The momentum equation then reduces to
        \begin{equation}
            \label{Bar_rho_equation}
            \left(a\bar\rho^\gamma-\bar f\bar g^{-2}\right)'
                =2r^{-1}\left(\bar f\bar g^{-2}-\bar f^{-1}\right).
        \end{equation}
        The second relation in \eqref{Stationary_structure} gives
        \begin{equation}
            \label{Stationary_structure2}
            \bar g'=r^{-1}\left(1-\bar\rho\bar g^3\right)\bar g.
        \end{equation}
        Substituting $\bar f=\bar\rho^{-1}\bar g^{-2}$ and \eqref{Stationary_structure2} into
        \eqref{Bar_rho_equation}, we obtain
        \begin{equation}
            \label{Bar_rho_equation2}
            \begin{aligned}[b]
                \left(a\gamma\bar\rho^{\gamma-1}+\bar\rho^{-2}\bar g^{-4}\right)\bar\rho'
                &=2r^{-1}\left(\bar f\bar g^{-2}-\bar f^{-1}\right)
                    -4r^{-1}\left(\bar f\bar g^{-2}-\bar g^{-1}\right)\\[1mm]
                &=-2r^{-1}\left(\bar f^{-1}+\bar f\bar g^{-2}-2\bar g^{-1}\right)\\[1mm]
                &=-2r^{-1}\bar\rho\left(\bar g-\bar f\right)^2.
            \end{aligned}
        \end{equation}
        Thus, for $\bar\rho,\bar g>0$, solving the stationary problem under the structural constrains
        is equivalent to solving the system of ordinary differential equations
        \begin{equation}
            \label{ODE_equations}
            \left\{\begin{aligned}
                \bar\rho'&=-r^{-1}\frac{2\left(\bar g-\bar\rho^{-1}\bar g^{-2}\right)^2}{a\gamma\bar\rho^{\gamma-2}+\bar\rho^{-3}\bar g^{-4}},\\[1mm]
                \bar g'&=r^{-1}\left(1-\bar\rho\bar g^3\right)\bar g,
            \end{aligned}\right.
        \end{equation}
        with boundary and far-field conditions $\bar g(r_1)=G$ and
        $(\bar\rho,\bar g)(r)\to(1,1), \ r\to\infty$, respectively.

        \smallskip
        \noindent\emph{Step 2. Construction of the phase curve.}
        Wherever $\bar\rho\bar g^3\neq1$, dividing the first equation in \eqref{ODE_equations} by the
        second gives
        \begin{equation}
            \label{ODE_equations2}
            \frac{\mathrm{d}\bar\rho}{\mathrm{d}\bar g}
            =\frac{2\bar\rho\left(\bar\rho\bar g^3-1\right)}{\bar g\left(1+a\gamma\bar\rho^{\gamma+1}\bar g^4\right)}.
        \end{equation}
        We therefore seek the phase curve by solving the initial value problem
        \begin{equation}
            \label{ODE_equations3}
            \frac{\mathrm{d}R}{\mathrm{d}s}
            =\frac{2\left(Rs^3-1\right)}{a\gamma R^\gamma s^5+R^{-1}s},\qquad R(1)=1,
        \end{equation}
        where the initial condition $R(1)=1$ corresponds to the far-field state
        $(\bar{\rho},\bar{g})=(1,1)$.
        The right-hand side of \eqref{ODE_equations3} is smooth for $R>0,\,s>0$. The existence and
        uniqueness theorem for ordinary differential equations thus yields a unique smooth positive
        local solution.
        On the interval of existence of this positive solution, it follows from \eqref{ODE_equations3}
        that
        \begin{equation}
            \label{Stationary_monotonicity}
            \frac{\mathrm{d}}{\mathrm{d}s}\left[R(s)s^3\right]
            =\frac{R(s)s^2\left[1+2R(s)s^3+3a\gamma R(s)^{\gamma+1}s^4\right]}{1+a\gamma R(s)^{\gamma+1}s^4}>0,
        \end{equation}
        so $R(s)s^3$ is strictly increasing in $s$. Since $R(1)=1$, the quantities $R(s)s^3-1$ and $s-1$
        have the same sign. It follows from \eqref{ODE_equations3} that for $s>1$ we have $R'(s)>0$,
        whereas for $0<s<1$ we have $R'(s)<0$. Thus $R(s)>1$ for all $s\neq1$.

        For $s>1$, we have
        $$
            \frac{\mathrm{d}}{\mathrm{d}s}R(s)^\gamma
            =\frac{2\gamma R^{\gamma-1}\left(Rs^3-1\right)}{a\gamma R^\gamma s^5+R^{-1}s}<\frac{2}{as^2}.
        $$
        Integrating from $1$ to $s$, we obtain
        $$R(s)^\gamma<1+\frac{2}{a}\left(1-\frac{1}{s}\right)<1+\frac{2}{a},$$
        which implies
        \begin{equation}
            \label{ODE_ineq1}
            1<R(s)<\left(1+\frac2a\right)^{\frac{1}{\gamma}},\qquad s>1.
        \end{equation}
        For $0<s<1$, the inequality $R(s)s^3<1$ yields
        \begin{equation}
            \label{ODE_ineq2}
            1<R(s)<s^{-3}.
        \end{equation}
        By \eqref{ODE_ineq1} and \eqref{ODE_ineq2}, whenever $s$ ranges over a compact subset of
        $(0,\infty)$, the point $(s,R(s))$ remains in a compact subset of the region $s>0,\,R>0$. By the
        continuation theorem for ordinary differential equations, $R$ extends uniquely to a smooth
        positive solution on $(0,\infty)$.

        \smallskip
        \noindent\emph{Step 3. Existence and uniqueness of the stationary solution.}
        If $G=1$, the boundary value $\bar g(r_1)=1$ and the far-field condition
        $\lim_{r\to\infty}\bar g(r)=1$ imply that $\bar g'$ vanishes at some finite point.
    Both right-hand sides of \eqref{ODE_equations} then vanish at that point. Uniqueness for the initial
    value problem and the far-field condition yield
    $(\bar\rho,\bar u,\bar f,\bar g)=(1,0,1,1)$. Assume henceforth that $G\neq1$. Define
        \begin{equation}
            \label{Stationary_inverse_coordinate}
            X(s)=\int_s^G\frac{\mathrm{d}y}{y\left[R(y)y^3-1\right]}.
        \end{equation}
        If $G>1$, take $s \in (1,G]$. Then $R(s)s^3-1>0$, and $X(s)$ decreases
        monotonically to $0$. If $0<G<1$, take $s \in [G,1)$. Then $R(s)s^3-1<0$, and
        $X(s)$ increases monotonically from $0$. In both cases, $X(s)>0$ in the interior. Since $R(1)=1$
        and $R'(1)=0$, we have $s\left[R(s)s^3-1\right]=3(s-1)+O\left(|s-1|^2\right)$. Hence, as
        $s\to1$,
        \begin{equation}
            \label{Stationary_asymptotic}
            \frac{1}{s\left[R(s)s^3-1\right]}=\frac{1}{3(s-1)}+O(1),\qquad
            X(s)=-\frac{1}{3}\ln|s-1|+O(1).
        \end{equation}
        In particular, as $s\to1$, we have $X(s)\to+\infty$. Thus $X$ maps the intervals $(1,G]$ and
        $[G,1)$ bijectively onto $[0,\infty)$ in the two respective cases. Consequently, the relation
        \begin{equation}
            \label{Stationary_implicit}
            X(\bar g(r))=\ln(r/r_1),\qquad r\geq r_1
        \end{equation}
        uniquely determines a smooth function $\bar g(r)$. Set $\bar\rho(r)=R(\bar g(r))$.
        Differentiating \eqref{Stationary_implicit} gives $\eqref{ODE_equations}_2$, and applying the
        chain rule together with \eqref{ODE_equations3} gives $\eqref{ODE_equations}_1$. Moreover,
        $\bar g(r_1)=G$, and as $r\to\infty$ we have $(\bar\rho,\bar g)(r)\to(1,1)$. Setting $\bar u=0$
        and $\bar f=\bar\rho^{-1}\bar g^{-2}$, we obtain a smooth stationary solution
        $(\bar\rho,\bar u,\bar f,\bar g)$ satisfying \eqref{Stationary_boundary} and
        \eqref{Stationary_structure}.

        We now prove uniqueness. Let $(\bar\rho,\bar u,\bar f,\bar g)$ be any smooth positive stationary
        solution satisfying \eqref{Stationary_equation}, \eqref{Stationary_boundary}, and
        \eqref{Stationary_structure}. Then $(\bar\rho,\bar g)$ satisfies \eqref{ODE_equations}. If
        $\bar\rho(r_0)\bar g(r_0)^3=1$ at some point $r_0\geq r_1$, then both right-hand sides of
        \eqref{ODE_equations} evaluated at $r_0$ are equal to $0$. Thus the constant pair
        $(\bar\rho(r_0),\bar g(r_0))$ solves \eqref{ODE_equations} with the same initial data at $r_0$.
        By uniqueness for the initial value problem, $(\bar\rho,\bar g)$ is identically equal to
        $(\bar\rho(r_0),\bar g(r_0))$. The far-field condition forces this constant solution to be $(1,1)$,
        whence $G=1$. Thus, if $G\neq 1$, the function $\bar\rho\bar g^3-1$ never takes the value $0$ on
        $[r_1,\infty)$. By $\eqref{ODE_equations}_2$, the function $\bar g$ is strictly monotone. For
        $G>1$, $\bar g$ is strictly decreasing, and for $0<G<1$, $\bar g$ is strictly increasing. We may
        therefore take $s=\bar g(r)$ as the independent variable and write
        $\bar\rho(r)=\widetilde R(s)$. It follows from \eqref{ODE_equations2} that $\widetilde R$ solves
        the initial value problem \eqref{ODE_equations3}. Uniqueness for this problem gives
        $\widetilde R=R$, where $R$ is the phase curve constructed in the existence proof. Since
        \eqref{Stationary_implicit} uniquely determines $\bar{g}$, the smooth positive stationary solution is
        unique.

        \smallskip
        \noindent\emph{Step 4. Bounds and spatial decay of the stationary solution.}
        For a non-constant stationary solution, $\eqref{ODE_equations}_1$ gives $\bar{\rho}'<0$. For $G>1$, the
        preceding argument shows that $\bar{g}'<0$ and $\left(\bar{\rho}^{-1}\bar{g}^{-3}\right)'>0$.
        Hence
        $1<\bar{g}\leq G$,
        and \eqref{ODE_ineq1} further yields
        $$
        1<\bar\rho<\left(1+\frac{2}{a}\right)^{\frac{1}{\gamma}},\qquad
        \left(1+\frac{2}{a}\right)^{-\frac{1}{\gamma}}G^{-3}<\bar\rho^{-1}\bar g^{-3}<1.
        $$
        For $0<G<1$, we have $\bar{g}'>0$ and $\left(\bar{\rho}^{-1}\bar{g}^{-3}\right)'<0$. Thus
        $G\leq \bar{g}<1$, and \eqref{ODE_ineq2} gives
        $$
        1<\bar\rho\leq\bar\rho(r_1)<G^{-3},\qquad
        1<\bar\rho^{-1}\bar g^{-3}<G^{-3}.
        $$

        We next prove the spatial decay estimates \eqref{Stationary_spatial_decay}. They hold trivially
        when $G=1$, so we assume $G\neq1$. By \eqref{Stationary_asymptotic} and
        \eqref{Stationary_implicit}, for all sufficiently large $r$ we have
        \begin{equation}
            \label{Stationary_g_decay}
            |\bar g(r)-1|\leq Cr^{-3}.
        \end{equation}
        Using $R(1)=1$ and $R'(1)=0$, we obtain from Taylor's theorem that, on the closed interval with
        endpoints $G$ and $1$,
        \[
            |R(s)-1|\leq C|s-1|^2,\qquad
            |R'(s)|\leq C|s-1|,\qquad |R''(s)|\leq C.
        \]
        Combining these bounds with \eqref{Stationary_g_decay} gives $|\bar{\rho}-1|\leq Cr^{-6}$.
        Moreover, the identity $r\bar{g}'=\left(1-\bar{\rho}\bar{g}^3\right)\bar{g}$ implies
        $|\bar{g}'|\leq Cr^{-4}$, and hence $|\bar{\rho}'|=|R'(\bar{g})||\bar{g}'|\leq Cr^{-7}$. The
        same argument for the second derivatives yields $|\bar{g}''|\leq Cr^{-5}$ and
        $|\bar{\rho}''|\leq Cr^{-8}$. Finally, the decay estimates for $\bar{f}$ follow from
        $\bar{f}=\bar{\rho}^{-1}\bar{g}^{-2}$ and the decay estimates for $\bar{\rho}$ and $\bar{g}$.
    \end{proof}

    \section{Asymptotic stability of the spherically symmetric stationary solution}
    \label{Stability_sec}
    In this section, we prove the asymptotic stability of the spherically symmetric stationary solution
    obtained in Lemma \ref{Existence_stationary_lemma}. We introduce the perturbation variables
    $$
    W=(\tilde{\rho}, u, \tilde{f}, \tilde{g}):=(\rho-\bar{\rho}, u, f-\bar{f}, g-\bar{g}).
    $$
    In deriving the estimates below, we assume that $W$ is sufficiently smooth and satisfies the \textit{a
    priori} bound
    $$\left\|rW\right\|_{H^{1}}\leq \varepsilon_1 \ll 1.$$
    The Sobolev embedding gives $\left\|rW\right\|_{L^{\infty}}\leq C \varepsilon_1$. Together with the
    positive lower and upper bounds on the stationary solution, this implies that, for $\varepsilon_1$
    sufficiently small, $\rho$, $f$, and $g$ admit uniform positive lower and upper bounds depending
    only on $a$, $\gamma$, $G$, and $\varepsilon_1$. Thus the coefficients of the system remain
    nondegenerate. Since the weight $r$ is unbounded at infinity, we first establish the following lemma
    to justify integration by parts.

    \begin{lemma}[Integration by parts]
        \label{Integration_by_parts_lemma}
        The following statements hold for every $r_1>0$.
        \begin{enumerate}[label=\textup{(\roman*)},leftmargin=*]
            \item If $A(r)$ and $B(r)$ are absolutely continuous on $(r_1, \infty)$ and
            $r^{-1}AB$, $A\partial_rB$, $B\partial_rA\in L^1(r_1, \infty)$,
            then
            \begin{equation}
                \label{Weighted_spatial_integration_by_parts}
                \int_{r_1}^{\infty} A\partial_rB\,\mathrm{d}r
                =-A(r_1)B(r_1)-\int_{r_1}^{\infty} B\partial_rA\,\mathrm{d}r.
            \end{equation}
            In particular, the boundary term vanishes if $A(r_1)B(r_1)=0$.

            \item Let $0<T<\infty$ and suppose that $A(r,t)$ and $B(r,t)$ satisfy
            $$
                \begin{aligned}
                    &A\in C([0,T];H^1(r_1, \infty)),\qquad B\in C([0,T];H_0^1(r_1, \infty)),\\
                    &\partial_tA,\ \partial_tB\in L^2(0,T;L^2(r_1, \infty)).
                \end{aligned}
            $$
            Then for all $0\leq s<t\leq T$, we have
            \begin{equation}
                \label{Weighted_time_cross_integration}
                \begin{aligned}
                    \int_s^t\int_{r_1}^{\infty}\partial_rA\,\partial_\tau B\,\mathrm{d}r\mathrm{d}\tau
                    =&-\left.\int_{r_1}^{\infty} A\partial_rB(\tau)\,\mathrm{d}r\right|_s^t
                    +\int_s^t\int_{r_1}^{\infty}\partial_\tau A\,\partial_rB\,\mathrm{d}r\mathrm{d}\tau.
                \end{aligned}
            \end{equation}
            If, in addition, $\partial_r^2B\in L^2(0,T;L^2(r_1, \infty))$, then
            \begin{equation}
                \label{Weighted_time_gradient_integration}
                \int_s^t\int_{r_1}^{\infty}\partial_r^2B\,\partial_\tau B\,\mathrm{d}r\mathrm{d}\tau
                =-\frac12\left.\int_{r_1}^{\infty}(\partial_rB)^2(\tau)\,\mathrm{d}r\right|_s^t.
            \end{equation}
        \end{enumerate}
    \end{lemma}
    \begin{proof}
        Choose a smooth cutoff function $\chi \in C_0^{\infty}\left(\mathbb{R^+}\right)$ such that
        $0\leq\chi\leq 1$ and
        $$
           \chi=1 \text{ in } [0, 1], \quad \chi=0 \text{ in } [2, \infty), \quad |\chi'|\leq 2.
        $$
        For $R>\max\{r_1,1\}$, set $\chi_R(r)=\chi(\frac{r}{R})$.
        Then $\operatorname{supp}\chi_R'\subset[R,2R]$ and $|\chi_R'|\leq \frac{2}{R}$.

        To prove \textup{(i)}, we integrate by parts with the cutoff $\chi_R$ to obtain
        $$
            \int_{r_1}^{\infty}\chi_R A\partial_rB\,\mathrm{d}r
            =-A(r_1)B(r_1)-\int_{r_1}^{\infty}\chi_R B\partial_rA\,\mathrm{d}r
            -\int_{r_1}^{\infty}\chi_R'AB\,\mathrm{d}r.
        $$
        Since
        $$
            \left|\int_{r_1}^{\infty}\chi_R'AB\,\mathrm{d}r\right|
            \leq\frac{2}{R}\int_R^{2R}|AB|\,\mathrm{d}r
            \leq4\int_R^{2R}\frac{|AB|}{r}\,\mathrm{d}r \to 0,
        $$
        letting $R\to\infty$ yields \eqref{Weighted_spatial_integration_by_parts}.

        To prove \textup{(ii)}, we first integrate by parts in space using the cutoff
        and then integrate in time to obtain
        $$
        \begin{aligned}
            \int_s^t\int_{r_1}^{\infty}\chi_R\partial_rA\,\partial_\tau B\,\mathrm{d}r\mathrm{d}\tau
            =&-\left.\int_{r_1}^{\infty}\chi_R A\partial_rB(\tau)\,\mathrm{d}r\right|_s^t+\int_s^t\int_{r_1}^{\infty}\chi_R\partial_\tau A\partial_rB\,\mathrm{d}r\mathrm{d}\tau
            \\[1mm]&-\int_s^t\int_{r_1}^{\infty}\chi'_R  A\partial_{\tau}B\,\mathrm{d}r\mathrm{d}\tau.
        \end{aligned}
        $$
        By Cauchy's inequality,
        \begin{equation}
            \label{Weighted_time_cutoff_error}
            \left|\int_s^t\int_{r_1}^{\infty}\chi'_R  A\partial_{\tau}B\,\mathrm{d}r\mathrm{d}\tau\right|\leq\frac{2}{R}
            \left\|A\right\|_{L^2(s,t;L^2(r_1,\infty))}
            \left\|\partial_tB\right\|_{L^2(s,t;L^2(r_1, \infty))}\to 0.
        \end{equation}
        Letting $R\to\infty$ yields \eqref{Weighted_time_cross_integration}.
        The same argument gives \eqref{Weighted_time_gradient_integration}.
    \end{proof}
    In what follows, part (i) of the lemma justifies spatial integration by parts and part (ii)
    justifies space-time integration by parts. Formally, the integral of a total derivative over the
    domain is zero whenever the boundary terms vanish.

\subsection{Basic energy estimate}
\label{Basic_norm_subsec}
    We now derive the basic energy estimate for the perturbation $W$.
    \begin{lemma}
        \label{Basic_norm_lemma}
        If $\varepsilon_1$ is sufficiently small, then
        \begin{equation}
            \label{Basic_norm5}
            \left\|rW\right\|^2+\int_0^t\left\|\left(r\partial_r u,u\right)\right\|^2\,\mathrm{d}\tau
            \leq C\left\|r\left(\rho_0-\bar\rho,u_0\right)\right\|^2.
        \end{equation}
    \end{lemma}
    \begin{proof}
        Define
        \begin{equation}
            \label{Energy_H12}
            \begin{aligned}
                \mathcal H_1(\rho,\bar\rho)
                :=&\frac{a}{\gamma-1}\rho^{\gamma-1}
                -\frac{a\gamma}{\gamma-1}\bar\rho^{\gamma-1}
                +a\bar\rho^\gamma\rho^{-1},\\[1mm]
                \mathcal H_2(f,\bar f,g,\bar g)
                :=&\frac12(f-\bar f)^2+(g-\bar g)^2,
            \end{aligned}
        \end{equation}
        where $\mathcal H_1$ corresponds to the relative entropy for the Navier--Stokes equations and
        $\mathcal H_2$ is the relative elastic potential energy associated with the elastic force.
        From \eqref{Symmetric_equation} we obtain
        \begin{equation}
            \label{Dt_H1}
            \begin{aligned}[b]
                r^2\partial_t\left(\rho\mathcal{H}_1\right)=&-\frac{a\gamma}{\gamma-1}\left(\rho^{\gamma-1}-\bar{\rho}^{\gamma-1}\right)\partial_r\left(r^2\rho u\right)
                \\[1mm]=&-\frac{a\gamma}{\gamma-1}\partial_r\left[r^2\rho u\left(\rho^{\gamma-1}-\bar{\rho}^{\gamma-1}\right)\right]+r^2u\partial_r\left(a\rho^{\gamma}\right)-a\gamma\bar{\rho}^{\gamma-2}\partial_r \bar{\rho} r^2 \rho u.
            \end{aligned}
        \end{equation}
        For the relative elastic potential energy, we find
        \begin{equation}
            \label{Dt_H2}
            \begin{aligned}[b]
                r^2\partial_t\left(\rho\mathcal{H}_2\right)=&-\mathcal{H}_2\partial_r\left(r^2\rho u\right)+r^2 \rho \left[\left(f-\bar{f}\right)\partial_t f+2\left(g-\bar{g}\right)\partial_t g\right]
                \\[1mm]=&-\partial_r\left(r^2 \rho u \mathcal{H}_2\right)+r^2\rho u\left(f-\bar{f}\right)\left(\partial_r f-\partial_r \bar{f}\right)+2r^2\rho u\left(g-\bar{g}\right)\left(\partial_r g-\partial_r \bar{g}\right)
                \\[1mm]&+r^2\rho\left(f-\bar{f}\right)\left(f\partial_r u-u\partial_r f\right)+2r^2\rho \left(g-\bar{g}\right)\left(gur^{-1}-u\partial_r g\right)
                \\[1mm]=&-\partial_r\left(r^2 \rho u \mathcal{H}_2\right)-r^2\rho u\left(f-\bar{f}\right)\partial_r \bar{f}-2r^2\rho u\left(g-\bar{g}\right)\partial_r \bar{g}
                \\[1mm]&+r^2\rho \left(f-\bar{f}\right)f\partial_r u+2r\rho ug\left(g-\bar{g}\right)
                \\[1mm]=&-\partial_r\left(r^2 \rho u \mathcal{H}_2\right)+\partial_r\left[r^2\rho uf\left(f-\bar{f}\right)\right]-2r\rho uf\left(f-\bar{f}\right)-r^2u\partial_r\left[\rho f\left(f-\bar{f}\right)\right]
                \\&+2r\rho ug\left(g-\bar{g}\right)-r^2\rho u\left(f-\bar{f}\right)\partial_r \bar{f}-2r^2\rho u\left(g-\bar{g}\right)\partial_r \bar{g}.
            \end{aligned}
        \end{equation}
        For the kinetic energy, we obtain
        \begin{equation}
            \label{Dt_u2}
            \begin{aligned}[b]
                r^2\partial_t\left(\frac{1}{2}\rho u^2\right)=&-\frac{1}{2}u^2\partial_r\left(r^2\rho u\right)-r^2\rho u^2\partial_r u+\nu r^2u\partial_r\left[r^{-2}\partial_r\left(r^2 u\right)\right]
                \\&+2ru\left(fg^{-2}-f^{-1}\right)-r^2u\partial_r\left(a\rho^{\gamma}-fg^{-2}\right)
                \\=&-\partial_r\left(\frac{1}{2}r^2\rho u^3\right)+\nu\partial_r\left[u\partial_r\left(r^2 u\right)\right]-\nu r^{-2}\left[\partial_r\left(r^2u\right)\right]^2
                \\&+2ru\left(fg^{-2}-f^{-1}\right)-r^2u\partial_r\left(a\rho^{\gamma}\right)+r^2 u\partial_r\left(fg^{-2}\right).
            \end{aligned}
        \end{equation}
        We add \eqref{Dt_H1}--\eqref{Dt_u2} and integrate over $(r_1,\infty)$ with respect to $r$. Using
        the structural constrain $\rho fg^2=1$ and integrating by parts, we obtain
        \begin{equation}
            \label{Basic_norm3}
            \begin{aligned}[b]
                &\frac{\mathrm d}{\mathrm dt}\int r^2\rho
                \left(\frac12u^2+\mathcal H_1+\mathcal H_2\right)\,\mathrm dr
                +\nu\int r^{-2}\left[\partial_r(r^2u)\right]^2\,\mathrm dr\\[1mm]
                =&\int r^2u\left[-a\gamma\bar{\rho}^{\gamma-2}\partial_r \bar{\rho}\rho+2r^{-1}\rho\left(f\bar{f}-g\bar{g}\right)+\partial_r\left(\bar{f}g^{-2}\right)-\rho\left(f-\bar{f}\right)\partial_r\bar{f}-2\rho\left(g-\bar{g}\right)\partial_r \bar{g}\right]\,\mathrm{d} r
                \triangleq \,\mathcal I.
            \end{aligned}
        \end{equation}
        In particular, integration by parts allows us to rewrite the viscous dissipation as
        \begin{equation}
            \label{Dissipation}
            \begin{aligned}[b]
                \int r^{-2}\left[\partial_r(r^2u)\right]^2\,\mathrm dr
                & =\int\left[r^2(\partial_r u)^2+4u^2+4ru\partial_r u\right]\,\mathrm dr\\[1mm]
                & =\int\left[r^2(\partial_r u)^2+2u^2
                +2\partial_r(ru^2)\right]\,\mathrm dr=\int\left[r^2(\partial_r u)^2+2u^2\right]\,\mathrm dr.
            \end{aligned}
        \end{equation}

        We now consider the remainder $\mathcal I$.
        The stationary equation \eqref{Bar_rho_equation} and the structural constrains
        \eqref{Stationary_structure} and \eqref{Stationary_structure2} give
        \begin{equation}
            \label{Energy_steady_identity}
            \begin{aligned}[b]
                a\gamma\bar\rho^{\gamma-2}\partial_r\bar\rho
                & =\bar\rho^{-1}\partial_r(\bar f\bar g^{-2})
                +2r^{-1}\bar\rho^{-1}(\bar f\bar g^{-2}-\bar f^{-1})\\[1mm]
                & =\bar f\partial_r\bar f
                -2\bar f^2\bar g^{-1}\partial_r\bar g
                +2r^{-1}(\bar f^2-\bar g^2)\\[1mm]
                & =\bar f\partial_r\bar f+2r^{-1}\bar g(\bar f-\bar g).
            \end{aligned}
        \end{equation}
        Substituting \eqref{Energy_steady_identity} into the remainder $\mathcal I$ and using \eqref{Structure2} and \eqref{Stationary_structure2}, we obtain
        \begin{equation}
            \label{Reform_I}
            \begin{aligned}[b]
                \mathcal I
                =&-\int 2r\rho u\left(\bar{f}\bar{g}-\bar{g}^2+\bar{g}g-\bar{f}g+\bar{g}g-\bar{g}^2-\bar{f}^{-1}\bar{g}^{2}g+\bar{f}^{-1}\bar{g}^3\right)\,\mathrm{d}r
                \\[1mm]=&-\int 2r\rho u\left(-\bar{f}+2\bar{g}-\bar{f}^{-1}\bar{g}^2\right)\left(g-\bar{g}\right)\,\mathrm{d}r.
            \end{aligned}
        \end{equation}
        Since the coefficient $-\bar{f}+2\bar{g}-\bar{f}^{-1}\bar{g}^2$ of the stationary solution
        may not be small, we still cannot estimate $\mathcal I$ directly. The key observation is
        that the special structure of $\mathcal I$ allows us to write it exactly as a total time derivative.
        Indeed, using \eqref{Structure2} to rewrite the evolution equation for $g$, we obtain
        \begin{equation}
            \label{Relation_ug}
            \partial_t g=r^{-1}ug-u\partial_r g
            =r^{-1}f^{-1}g^2u=r^{-1}\rho g^4u,
        \end{equation}
        so that \eqref{Reform_I} becomes
        \begin{equation}
            \label{Reform_I2}
            \begin{aligned}[b]
                \mathcal I
                & =-2\int r^2\left(-\bar{f}+2\bar{g}-\bar{f}^{-1}\bar{g}^2\right)
                \left(g-\bar g\right)g^{-4}\partial_t g\,\mathrm dr
                \\[1mm]& =2\int r^2\bar{f}^{-1}\left(\bar{f}-\bar{g}\right)^2\left(g-\bar{g}\right)g^{-4}\partial_t g\,\mathrm{d}r
                \\[1mm]& =\frac{\mathrm d}{\mathrm dt}\int r^2\bar{f}^{-1}\left(\bar{f}-\bar{g}\right)^2\left(-g^{-2}+\frac{2}{3}\bar{g}g^{-3}+\frac{1}{3}\bar{g}^{-2}\right)\,\mathrm dr
                \\[1mm]& =\frac{1}{3}\frac{\mathrm d}{\mathrm dt}\int r^2\bar{f}^{-1}\bar{g}^{-2}\left(\bar{f}-\bar{g}\right)^2g^{-3}\left(g-\bar{g}\right)^2\left(g+2\bar{g}\right) \,\mathrm{d}r.
            \end{aligned}
        \end{equation}
        Define
        \begin{equation}
            \label{Reform_I5}
            \mathcal H_3(f,\bar f,g,\bar g)
            :=-\frac{1}{3}\bar{f}^{-1}\bar{g}^{-2}\left(\bar{f}-\bar{g}\right)^2f g^{-1}\left(g-\bar{g}\right)^2\left(g+2\bar{g}\right),
        \end{equation}
        and set $\widehat{\mathcal H}:=\mathcal H_1+\mathcal H_2+\mathcal H_3$. Combining
        \eqref{Basic_norm3}, \eqref{Dissipation}, and \eqref{Reform_I2}, we obtain the identity
        \begin{equation}
            \label{Basic_norm4}
            \frac{\mathrm d}{\mathrm dt}\int r^2\rho
            \left(\frac12u^2+\widehat{\mathcal H}\right)\,\mathrm dr
            +\nu\int\left[r^2(\partial_r u)^2+2u^2\right]\,\mathrm dr=0.
        \end{equation}

        Since $\mathcal H_3\leq0$, we cannot conclude that $\widehat{\mathcal H}$ is positive definite.
        Thus \eqref{Basic_norm4} alone may not yield the desired basic energy estimate. To analyze the
        sign of $\widehat{\mathcal H}$, we first use the structural constrains to express
        $\widehat{\mathcal{H}}$ as a function of $\rho$, $\bar{\rho}$, $g$, and $\bar{g}$. We have
        $$
        \begin{aligned}
            \widehat{\mathcal{H}}\left(\rho, \bar{\rho}, g, \bar{g}\right)=&\frac{a}{\gamma-1}\rho^{\gamma-1}-\frac{a\gamma}{\gamma-1}\bar{\rho}^{\gamma-1}+a\bar{\rho}^{\gamma}\rho^{-1}+\frac{1}{2}\left(\rho^{-1}g^{-2}-\bar{\rho}^{-1}\bar{g}^{-2}\right)^2
            \\&+\left[1-\frac{1}{3}\bar{\rho}\left(\bar{\rho}^{-1}\bar{g}^{-2}-\bar{g}\right)^2\rho^{-1}g^{-3}\left(g+2\bar{g}\right)\right]\left(g-\bar{g}\right)^2.
        \end{aligned}
        $$
        Direct differentiation gives
        $$\left.\partial_{\rho}\widehat{\mathcal{H}}\right|_{\left(\bar{\rho},\bar{g}\right)}=\left.\partial_{g}\widehat{\mathcal{H}}\right|_{\left(\bar{\rho},\bar{g}\right)}=0.$$
        For $(\rho, g)$ near the corresponding components $\left(\bar{\rho},\bar{g}\right)$ of the
        stationary solution, the positive definiteness of $\widehat{\mathcal{H}}$ follows if its Hessian at
        $\left(\bar{\rho},\bar{g}\right)$ is positive definite. To examine this Hessian, we introduce
        two positive dimensionless variables that depend only on the stationary solution. We set
        \begin{equation}
            \label{Def_theta_Z}
            \theta(r):=\bar\rho^{-1}\bar g^{-3}(r),
            \qquad Z(r):=a\gamma\bar\rho^{\gamma+1}\bar{g}^4(r).
        \end{equation}
        Using the stationary equations to compute their derivatives, we obtain
        \begin{equation}
            \label{Diff_theta_Z}
            \begin{aligned}
                \theta'&=-\bar{\rho}^{-2}\bar{g}^{-3}\bar{\rho}'-3\bar{\rho}^{-1}\bar{g}^{-4}\bar{g}'
                \\[1mm]&=-r^{-1}\frac{\left(\theta-1\right)}{\theta\left(Z+1\right)}\left(3\theta Z+\theta+2\right),
                \\[1mm]Z'&=a\gamma\left(\gamma+1\right)\bar{\rho}^{\gamma}\bar{g}^4\bar{\rho}'+4a\gamma\bar{\rho}^{\gamma+1}\bar{g}^3\bar{g}'
                \\[1mm]&=r^{-1}\frac{2\left(\theta-1\right)Z}{\theta^2\left(Z+1\right)}\left[2\theta Z-\left(\gamma-1\right)\theta+\gamma+1\right].
            \end{aligned}
        \end{equation}
        Evaluating the Hessian of $\widehat{\mathcal{H}}$ with respect to $(\rho, g)$ at
        $\left(\bar{\rho},\bar{g}\right)$ and expressing its entries in terms of the dimensionless
        variables $\theta$ and $Z$, we find
        \begin{equation}
            \label{Hessian_H}
            \begin{aligned}
                \left.\partial_{\rho}^2\widehat{\mathcal{H}}\right|_{\left(\bar{\rho},\bar{g}\right)}&=\theta^4 \left(Z+1\right)\bar{g}^8,
                \\[1mm]\left.\partial_{\rho}\partial_{g}\widehat{\mathcal{H}}\right|_{\left(\bar{\rho},\bar{g}\right)}&=2\theta^3\bar{g}^4,
                \\[1mm]\left.\partial_{g}^2\widehat{\mathcal{H}}\right|_{\left(\bar{\rho},\bar{g}\right)}&=2\theta\left(\theta+2\right).
            \end{aligned}
        \end{equation}
        Its determinant is
        $$\det \left. \mathrm{Hess} \ \widehat{\mathcal{H}}\right|_{\left(\bar{\rho},\bar{g}\right)}=2\theta^5\bar{g}^8\left[\left(\theta+2\right)Z+2-\theta\right],$$
        which is negative when $\theta>2$ and $0<Z<\frac{\theta-2}{2+\theta}$. By
        Lemma \ref{Existence_stationary_lemma}, if $G \geq 1$, then $\theta\leq1$ everywhere, so the
        Hessian is positive definite. For $G<1$, however, we cannot rule out a loss of positive
        definiteness.

        To compensate for the possible loss of positive definiteness of
        $\left.\mathrm{Hess} \ \widehat{\mathcal{H}}\right|_{\left(\bar{\rho},\bar{g}\right)}$, we use
        the differential form of the structural relations to modify $\widehat{\mathcal{H}}$ by adding a
        term whose weighted integral vanishes.
        Specifically, let $J=J(r)$ be a function of $r$ to be determined, and define
        \begin{equation}
            \label{Def_H4}
            \mathcal{H}_4:=\frac1{r^2\rho}\partial_r\left[J(g-\bar g)^2\right].
        \end{equation}
        Using the structural relations \eqref{Structure2} and \eqref{Stationary_structure2}, we can
        rewrite $\mathcal{H}_4$ as
        \begin{equation}
            \label{Reform_H4}
            \mathcal{H}_4=2r^{-3}\rho^{-1}\left(g-\bar{g}\right)\left(1-\rho g^3\right)g J-2r^{-3}\rho^{-1}\left(g-\bar{g}\right)\left(1-\bar{\rho}\bar{g}^3\right)\bar{g}J+r^{-2}\rho^{-1}\left(g-\bar{g}\right)^2\frac{\mathrm{d}J}{\mathrm{d}r}.
        \end{equation}
        Provided that $J$ does not grow too rapidly with $r$, we have
        \begin{equation}
            \label{Zero_int}
            \int r^2\rho \mathcal{H}_4\,\mathrm{d}r=0.
        \end{equation}
        Thus, adding $\mathcal{H}_4$ to $\widehat{\mathcal{H}}$ leaves the weighted integral over
        $(r_1,\infty)$ unchanged. Setting $\mathcal{H}=\widehat{\mathcal{H}}+\mathcal{H}_4$,
        we deduce from \eqref{Basic_norm4} and \eqref{Zero_int} that
        \begin{equation}
            \label{Basic_norm6}
            \frac{\mathrm d}{\mathrm dt}\int r^2\rho
            \left(\frac12u^2+\mathcal H\right)\,\mathrm dr
            +\nu\int\left[r^2(\partial_r u)^2+2u^2\right]\,\mathrm dr=0.
        \end{equation}
        For each fixed $r>r_1$, $\mathcal{H}_4$ is a function of $\rho$, $\bar{\rho}$, $g$, and
        $\bar{g}$. Computing the Hessian of $\mathcal{H}_4$ with respect to $(\rho, g)$ at
        $(\bar{\rho}, \bar{g})$ as before, we obtain
        \begin{equation}
            \label{Hessian_H4}
            \begin{aligned}
                \left.\partial_{\rho}^2\mathcal{H}_4\right|_{\left(\bar{\rho},\bar{g}\right)}&=0,
                \\\left.\partial_{\rho}\partial_g\mathcal{H}_4\right|_{\left(\bar{\rho},\bar{g}\right)}&=-2r^{-3}\bar{\rho}^{-1}\bar{g}^4J,
                \\\left.\partial_{g}^2\mathcal{H}_4\right|_{\left(\bar{\rho},\bar{g}\right)}&=4r^{-3}\bar{\rho}^{-1}\left(1-4\bar{\rho}\bar{g}^3\right)J+2r^{-2}\bar{\rho}^{-1}\frac{\mathrm{d}J}{\mathrm{d}r}.
            \end{aligned}
        \end{equation}
        In view of \eqref{Hessian_H} and \eqref{Hessian_H4}, we match the forms of $\mathcal{H}_4$ and
        $\mathcal{H}$ by taking $J$ as
        \begin{equation}
            \label{Def_j}
            J=r^3\bar{\rho}\theta^2 j,
        \end{equation}
        where $j=j(\theta,Z)$ is a function of $\theta$ and $Z$ alone. Using
        \eqref{ODE_equations} and $\eqref{Diff_theta_Z}$, we obtain
        \begin{equation}
            \label{Diff_J}
            \begin{aligned}[b]
                \frac{\mathrm{d}J}{\mathrm{d}r}=&\,3r^2\bar{\rho}\theta^2j+r^3\bar{\rho}'\theta^2j+2r^3\bar{\rho}\theta\theta'j+r^3\bar{\rho}\theta^2\partial_{\theta}j\theta'+r^3\bar{\rho}\theta^2\partial_{Z}jZ'
                \\[1mm]=&\,3r^2\bar{\rho}\theta^2 j-2r^2\bar{\rho}\frac{\left(1-\theta\right)^2}{Z+1}j-2r^2\bar{\rho}\frac{\theta-1}{Z+1}\left(3\theta Z+\theta+2\right)j-r^2\bar{\rho}\frac{\theta-1}{Z+1}\left(3\theta Z+\theta+2\right)\theta \partial_{\theta}j
                \\&+2r^2\bar{\rho}\frac{\theta-1}{Z+1}\left[2\theta Z-\left(\gamma-1\right)\theta+\gamma+1\right]Z\partial_{Z}j.
            \end{aligned}
        \end{equation}
        Substituting \eqref{Def_j} and \eqref{Diff_J} into \eqref{Hessian_H4} gives
        \begin{equation}
            \label{Hessian_H4_j}
            \begin{aligned}
                \left.\partial_{\rho}^2\mathcal{H}_4\right|_{\left(\bar{\rho},\bar{g}\right)}&= 0,
                \\ \left.\partial_{\rho}\partial_g\mathcal{H}_4\right|_{\left(\bar{\rho},\bar{g}\right)}&=-2\bar{g}^4\theta^2j,
                \\ \left.\partial_{g}^2\mathcal{H}_4\right|_{\left(\bar{\rho},\bar{g}\right)}&= \left(10\theta^2-16\theta\right)j-\frac{\theta-1}{Z+1}\left(12\theta Z+8\theta+4\right)j-\frac{\theta-1}{Z+1}\left(6\theta Z+2\theta+4\right)\theta \partial_{\theta}j
                \\&+\frac{\theta-1}{Z+1}\left(8\theta Z-4\left(\gamma-1\right)\theta+4\gamma+4\right)Z\partial_Zj.
            \end{aligned}
        \end{equation}
        Combining this with \eqref{Hessian_H}, we obtain
        \begin{equation}
            \label{Hessian_H_compensate}
            \begin{aligned}
                \left.\partial_{\rho}^2\mathcal{H}\right|_{\left(\bar{\rho},\bar{g}\right)}&=\bar{g}^8\theta^4\left(Z+1\right),
                \\\left.\partial_{\rho}\partial_g\mathcal{H}\right|_{\left(\bar{\rho},\bar{g}\right)}&=2\bar{g}^4\theta^2\left(\theta-j\right),
                \\\left.\partial_{g}^2\mathcal{H}\right|_{\left(\bar{\rho},\bar{g}\right)}&=2\theta^2+4\theta+\left(10\theta^2-16\theta\right)j-\frac{\theta-1}{Z+1}\left(12\theta Z+8\theta+4\right)j
                \\&-\frac{\theta-1}{Z+1}\left(6\theta Z+2\theta+4\right)\theta \partial_{\theta}j
                +\frac{\theta-1}{Z+1}\left[8\theta Z-4\left(\gamma-1\right)\theta+4\gamma+4\right]Z\partial_Zj.
            \end{aligned}
        \end{equation}

        We now choose $j(\theta, Z)$ so that
        $\left. \mathrm{Hess} \ \mathcal{H}\right|_{\left(\bar{\rho},\bar{g}\right)}$ is positive
        definite. Define
        $$
        \begin{aligned}[b]
            \mathcal{E}_j:=&\left(2\theta^2+4\theta\right)\left(Z+1\right)+\left(10\theta^2-16\theta\right)\left(Z+1\right)j-\left(\theta-1\right)\left(12\theta Z+8\theta+4\right)j
            \\&-\left(\theta-1\right)\left(6\theta Z+2\theta+4\right)\theta \partial_{\theta}j+\left(\theta-1\right)\left[8\theta Z-4\left(\gamma-1\right)\theta+4\gamma+4\right]Z\partial_{Z}j-4\left(\theta-j\right)^2,
        \end{aligned}
        $$
        so that
        $$\det \left. \mathrm{Hess} \ \mathcal{H}\right|_{\left(\bar{\rho},\bar{g}\right)}=\bar{g}^8\theta^4\mathcal{E}_j.$$
        Taking $j=\frac{1-\theta}{2}$ and simplifying the expression for $\mathcal{E}_j$, we find
        \begin{equation}
            \label{Positive_define_H}
            \begin{aligned}[b]
                \mathcal{E}_j=&\left(2\theta^2+4\theta\right)\left(Z+1\right)+\left(5\theta^2-8\theta\right)(1-\theta)(Z+1)+\left(\theta-1\right)^2\left(6\theta Z+4\theta+2\right)
                \\[1mm]&\,+\theta\left(\theta-1\right)\left(3\theta Z+\theta+2\right)-\left(3\theta-1\right)^2
                \\[1mm]=&\left(4\theta^3+2\theta\right)Z+\theta^2+1.
            \end{aligned}
        \end{equation}
        For all $\theta$, $Z>0$, we have $\mathcal{E}_j>1$. By Lemma \ref{Existence_stationary_lemma},
        both $\bar{g}$ and $\theta$ are bounded away from zero uniformly in $r$. Consequently, for fixed
        $a$, $\gamma$, and $G$, there is a positive constant $C$ depending only on these parameters such
        that
        $$\left.\partial_{\rho}^2\mathcal{H}\right|_{\left(\bar{\rho},\bar{g}\right)}\geq C^{-1}, \qquad \det \left. \mathrm{Hess} \ \mathcal{H}\right|_{\left(\bar{\rho},\bar{g}\right)}\geq C^{-1}.$$
        Thus $\left. \mathrm{Hess} \ \mathcal{H}\right|_{\left(\bar{\rho},\bar{g}\right)}$ is uniformly
        positive definite in $r$. If $\varepsilon_1$ is sufficiently small, Taylor's theorem yields a
        positive constant $C$ independent of $r$ such that
        $$C^{-1}(\tilde{\rho}^2+\tilde{g}^2)\leq \mathcal{H} \leq C(\tilde{\rho}^2+\tilde{g}^2).$$
        For fixed $G>0$, the function $J=\frac{1}{2}r^3\bar{\rho}\theta^2(1-\theta)$ satisfies
        $|J|\leq Cr^3$, which justifies \eqref{Zero_int} by using (i) in lemma \ref{Integration_by_parts_lemma} and the .
        Moreover, since $\tilde{f}=\rho^{-1}g^{-2}-\bar{\rho}^{-1}\bar{g}^{-2}$, we have
        $$
            |\tilde f|^2\leq C(|\tilde\rho|^2+|\tilde g|^2).
        $$
        Integrating \eqref{Basic_norm6} in time therefore yields
        \begin{equation}
            \label{Basic_norm7}
            \left\|rW\right\|^2
            +\int_0^t\left\|(r\partial_r u,u)\right\|^2\,\mathrm d\tau
            \leq C\left\|r(u_0,\rho_0-\bar{\rho},g_0-\bar g)\right\|^2.
        \end{equation}
        The structural conditions \eqref{Structure} and \eqref{Stationary_structure} give
        $$
        g_0(r)^{-3}-\bar g(r)^{-3}
        =3r^{-3}\int_{r_1}^r[\rho_0(s)-\bar\rho(s)]s^2\,\mathrm ds,
        $$
        and Hardy's inequality yields
        \begin{equation}
            \label{Initial_control}
            \begin{aligned}[b]
                \int r^{-4}\left(\int_{r_1}^r
                [\rho_0(s)-\bar\rho(s)]s^2\,\mathrm ds\right)^2\,\mathrm dr
                &=\frac23\int r^{-1}[\rho_0(r)-\bar\rho(r)]
                \left(\int_{r_1}^r[\rho_0(s)-\bar\rho(s)]s^2\,\mathrm ds\right)\,\mathrm dr\\[1mm]
                &\leq\frac{2}{3}\|r(\rho_0-\bar\rho)\|
                \left\|r^{-2}\int_{r_1}^r
                [\rho_0(s)-\bar\rho(s)]s^2\,\mathrm ds\right\|
                \\[1mm]&\leq C\|r(\rho_0-\bar\rho)\|^2.
            \end{aligned}
        \end{equation}
        Substituting \eqref{Initial_control} into \eqref{Basic_norm7} gives \eqref{Basic_norm5}.
    \end{proof}

\subsection{Dissipation estimates for the density and the deformation tensor}
    \label{Dissipation_subsec}
    In this subsection, we use the basic energy estimate \eqref{Basic_norm5} to derive a dissipation
    estimate for $(\tilde{\rho}, \tilde{f}, \tilde{g})$.
    \begin{lemma}
        \label{Deformation_dissipation_lemma}
        If $\varepsilon_1$ is sufficiently small, then
            \begin{equation}
                \label{Deformation_dissipation}
                \int_0^t \|(\tilde{\rho}, \tilde{f}, \tilde{g})\|^2\,\mathrm{d}\tau\leq C\left\|r\left(\rho_0-\bar{\rho}, u_0 \right)\right\|^2.
            \end{equation}
    \end{lemma}
    \begin{proof}
        Matsumura in \cite{Matsumura} studied the large-time behavior of spherically symmetric compressible
        isothermal flow in a bounded spherical shell in 3D. He used the viscous
        dissipation of $\left\|u\right\|^2$ in the radial system to derive a dissipation estimate for
        $\left\|\tilde{\rho}\right\|^2$, where $\tilde{\rho}$ denotes the density perturbation about a
        constant equilibrium.
        Following this idea, we use the dissipation of $\left\|u\right\|^2$ to derive a dissipation
        estimate for $\|(\tilde{\rho},\tilde{f},\tilde{g})\|^2$.

        Substituting the stationary equation \eqref{Bar_rho_equation} into
        $\eqref{Symmetric_equation}_2$ gives
        \begin{equation}
            \label{Reform_eq2}
            \begin{aligned}[b]
                & \rho\partial_t  u+\rho u\partial_r u+\partial_r \left(a\rho^{\gamma}-a\bar{\rho}^{\gamma}-fg^{-2}+\bar{f}\bar{g}^{-2}\right)
                \\[1mm]&\quad -2r^{-1}\left(fg^{-2}-\bar{f}\bar{g}^{-2}-f^{-1}+\bar{f}^{-1}\right)-\nu \partial_r\left[r^{-2}\partial_r \left(r^2 u\right)\right]=0.
            \end{aligned}
        \end{equation}
        Let $\psi\left(g\right)$ be a smooth function of $g$ to be chosen below.
        Multiplying \eqref{Reform_eq2} by $r\left[\psi\left(g\right)-\psi\left(\bar{g}\right)\right]$
        and integrating with respect to $r$, we obtain
        \begin{equation}
            \label{Dissipation_identity}
            \begin{aligned}[b]
                0=&\int r \rho \partial_t u \left[\psi\left(g\right)-\psi\left(\bar{g}\right)\right]\,\mathrm{d}r+\int r \rho  u \partial_r u\left[\psi\left(g\right)-\psi\left(\bar{g}\right)\right]\,\mathrm{d}r
                \\[1mm]&+\int r\partial_r \left(a\rho^{\gamma}-a\bar{\rho}^{\gamma}-fg^{-2}+\bar{f}\bar{g}^{-2}\right)\left[\psi\left(g\right)-\psi\left(\bar{g}\right)\right]\,\mathrm{d}r
                \\[1mm]&-\int 2\left(fg^{-2}-\bar{f}\bar{g}^{-2}-f^{-1}+\bar{f}^{-1}\right)\left[\psi\left(g\right)-\psi\left(\bar{g}\right)\right]\,\mathrm{d}r
                \\[1mm]&-\nu \int r\partial_r\left[r^{-2}\partial_r \left(r^2 u\right)\right]\left[\psi\left(g\right)-\psi\left(\bar{g}\right)\right]\,\mathrm{d}r
                \\[1mm]\triangleq&\, I_1+I_2+I_3+I_4+I_5.
            \end{aligned}
        \end{equation}
        For $I_1$, we have
        \begin{equation}
            \label{I_1}
            \begin{aligned}[b]
                I_1&=\int r \rho \partial_t u \left[\psi\left(g\right)-\psi\left(\bar{g}\right)\right]\,\mathrm{d}r
                \\[1mm]&=\frac{\mathrm{d}}{\mathrm{d}t}\int r\rho u \left[\psi\left(g\right)-\psi\left(\bar{g}\right)\right]\,\mathrm{d}r-\int r\partial_t \rho u \left[\psi\left(g\right)-\psi\left(\bar{g}\right)\right]\,\mathrm{d}r-\int r\rho u \psi'(g)\partial_t g\,\mathrm{d}r.
            \end{aligned}
        \end{equation}
        Integrating by parts in $I_2$ gives
        \begin{equation}
            \label{I_2}
            \begin{aligned}[b]
                I_2=&\int r \rho  u \partial_r u\left[\psi\left(g\right)-\psi\left(\bar{g}\right)\right]\,\mathrm{d}r
                \\[1mm]=&-\int ru\partial_r \left(\rho u\right) \left[\psi\left(g\right)-\psi\left(\bar{g}\right)\right]\,\mathrm{d}r-\int \rho u^2 \left[\psi\left(g\right)-\psi\left(\bar{g}\right)\right]\,\mathrm{d}r
                \\[1mm]&-\int r\rho u^2\left[\psi'\left(g\right)\partial_r g-\psi'\left(\bar{g}\right)\partial_r \bar{g}\right]\,\mathrm{d}r.
            \end{aligned}
        \end{equation}
        Combining \eqref{I_1} and \eqref{I_2} and using $\eqref{Symmetric_equation}_1$,
        \eqref{Relation_ug}, and the differential identities \eqref{Structure2}
        and \eqref{Stationary_structure2}, we can write the sum of $I_1$ and $I_2$ as
        \begin{equation}
            \label{I_12}
            \begin{aligned}[b]
                I_1+I_2=&\,\frac{\mathrm{d}}{\mathrm{d}t}\int r\rho u \left[\psi\left(g\right)-\psi\left(\bar{g}\right)\right]\,\mathrm{d}r+\int  \rho u^2 \left[\psi\left(g\right)-\psi\left(\bar{g}\right)\right]\,\mathrm{d}r-\int \rho f^{-1}g^2 \psi'(g)u^2\,\mathrm{d}r
                \\[1mm]&
                -\int \rho u^2\left[\psi'\left(g\right)\left(1-\rho g^3\right)g-\psi'\left(\bar{g}\right)\left(1-\bar{\rho} \bar{g}^3\right)\bar{g}\right]\,\mathrm{d}r.
            \end{aligned}
        \end{equation}
        For $I_3$, integration by parts and the structural constrains give
        \begin{equation}
            \label{I_3}
            \begin{aligned}[b]
                I_3=&\int r\partial_r \left(a\rho^{\gamma}-a\bar{\rho}^{\gamma}-fg^{-2}+\bar{f}\bar{g}^{-2}\right)\left[\psi\left(g\right)-\psi\left(\bar{g}\right)\right]\,\mathrm{d}r
                \\[1mm]=&-\int  \left(a\rho^{\gamma}-a\bar{\rho}^{\gamma}-fg^{-2}+\bar{f}\bar{g}^{-2}\right)\left[\psi\left(g\right)-\psi\left(\bar{g}\right)\right]\,\mathrm{d}r
                \\[1mm]&-\int  r \left(a\rho^{\gamma}-a\bar{\rho}^{\gamma}-fg^{-2}+\bar{f}\bar{g}^{-2}\right)\left[\psi'\left(g\right)\partial_r g-\psi'\left(\bar{g}\right)\partial_r \bar{g}\right]\,\mathrm{d}r
                \\[1mm]=&-\int  \left(a\rho^{\gamma}-a\bar{\rho}^{\gamma}-fg^{-2}+\bar{f}\bar{g}^{-2}\right)\left[\psi\left(g\right)-\psi\left(\bar{g}\right)\right]\,\mathrm{d}r
                \\[1mm]&-\int \left(a\rho^{\gamma}-a\bar{\rho}^{\gamma}-fg^{-2}+\bar{f}\bar{g}^{-2}\right)\left[\psi'\left(g\right)\left(1-\rho g^3\right)g-\psi'\left(\bar{g}\right)\left(1-\bar{\rho} \bar{g}^3\right)\bar{g}\right]\,\mathrm{d}r.
            \end{aligned}
        \end{equation}
        Using \eqref{I_3} to combine $I_3$ and $I_4$ and substituting $\rho^{-1}g^{-2}$ and
        $\bar{\rho}^{-1}\bar{g}^{-2}$ for $f$ and $\bar{f}$, we obtain
        \begin{equation}
            \label{I_34}
                I_3+I_4\triangleq \int \Psi\left(\rho, \bar{\rho}, g, \bar{g}\right)\,\mathrm{d}r,
        \end{equation}
        where
        $$
        \begin{aligned}
            \Psi&\left(\rho, \bar{\rho}, g, \bar{g}\right):=
            \\[1mm]& \left(a\rho^{\gamma}-a\bar{\rho}^{\gamma}-\rho^{-1}g^{-4}+\bar{\rho}^{-1}\bar{g}^{-4}\right)\left[\psi'\left(\bar{g}\right)\left(1-\bar{\rho} \bar{g}^3\right)\bar{g}-\psi'\left(g\right)\left(1-\rho g^3\right)g+\psi\left(\bar{g}\right)-\psi\left(g\right)\right]
            \\[1mm]&+2\left(-\rho^{-1}g^{-4}+\bar{\rho}^{-1}\bar{g}^{-4}+\rho g^2-\bar{\rho}\bar{g}^2\right)\left[\psi\left(g\right)-\psi\left(\bar{g}\right)\right].
        \end{aligned}
        $$
        For $I_5$, another integration by parts yields
        \begin{equation}
            \label{I_5}
            \begin{aligned}[b]
                I_5=&-\nu \int r\partial_r\left[r^{-2}\partial_r \left(r^2 u\right)\right]\left[\psi\left(g\right)-\psi\left(\bar{g}\right)\right]\,\mathrm{d}r
                \\[1mm]=&\, \nu \int r^{-2}\partial_r\left(r^2 u\right)\left[\psi'\left(g\right)\left(1-\rho g^3\right)g-\psi'\left(\bar{g}\right)\left(1-\bar{\rho} \bar{g}^3\right)\bar{g}\right]\,\mathrm{d}r
                \\[1mm]&+\nu \int r^{-2}\partial_r\left(r^2 u\right)\left[\psi\left(g\right)-\psi\left(\bar{g}\right)\right]\,\mathrm{d}r.
            \end{aligned}
        \end{equation}
        Combining \eqref{Dissipation_identity} with \eqref{I_12}, \eqref{I_34}, and \eqref{I_5},
        applying Cauchy's inequality, we obtain
        \begin{equation}
            \label{Dissipation_identity2}
            \begin{aligned}[b]
                &\frac{\mathrm{d}}{\mathrm{d}t}\int r\rho u \left[\psi\left(g\right)-\psi\left(\bar{g}\right)\right]\,\mathrm{d}r
                +\int \Psi\left(\rho, \bar{\rho}, g, \bar{g}\right)\,\mathrm{d}r
                \\[1mm]=&-\int \rho u^2 \left[\psi\left(g\right)-\psi\left(\bar{g}\right)\right]\,\mathrm{d}r+\int \rho f^{-1}g^2 \psi'(g)u^2\,\mathrm{d}r
                \\[1mm]&
                +\int \rho u^2\left[\psi'\left(g\right)\left(1-\rho g^3\right)g-\psi'\left(\bar{g}\right)\left(1-\bar{\rho} \bar{g}^3\right)\bar{g}\right]\,\mathrm{d}r
                \\[1mm]&- \nu \int r^{-2}\partial_r\left(r^2 u\right)\left[\psi'\left(g\right)\left(1-\rho g^3\right)g-\psi'\left(\bar{g}\right)\left(1-\bar{\rho} \bar{g}^3\right)\bar{g}\right]\,\mathrm{d}r
                \\[1mm]&-\nu \int r^{-2}\partial_r\left(r^2 u\right)\left[\psi\left(g\right)-\psi\left(\bar{g}\right)\right]\,\mathrm{d}r
                \\[1mm]\leq &\,C_{\delta}\left\|\left(r\partial_r u, u\right)\right\|^2+\delta\left\|\left(\tilde{\rho}, \tilde{g}\right)\right\|^2.
            \end{aligned}
        \end{equation}
        If, for sufficiently small $\varepsilon_1$, there exists a positive constant $C$ such that
        \begin{equation}
            \label{Dissipation_positive}
            \int\Psi\left(\rho, \bar{\rho}, g, \bar{g}\right)\,\mathrm{d}r\geq C^{-1}\int\left(\tilde{\rho}^2+\tilde{g}^2\right)\,\mathrm{d}r,
        \end{equation}
        then we can take $\delta=\frac{1}{2C}$ and use the dissipation of
        $\left\|\left(r\partial_r u, u\right)\right\|^2$ provided by the basic energy estimate to
        close \eqref{Dissipation_identity2}.

        We now prove \eqref{Dissipation_positive}.
        To simplify the analysis of $\Psi$, we introduce the functions
        $$
        \begin{aligned}
            \mathcal{A} \left(\rho, \bar{\rho}, g, \bar{g}\right)&=a\rho^{\gamma}-a\bar{\rho}^{\gamma}-\rho^{-1}g^{-4}+\bar{\rho}^{-1}\bar{g}^{-4},
            \\[1mm]\mathcal{B} \left(\rho, \bar{\rho}, g, \bar{g}\right)&=\psi'\left(\bar{g}\right)\left(1-\bar{\rho} \bar{g}^3\right)\bar{g}-\psi'\left(g\right)\left(1-\rho g^3\right)g+\psi\left(\bar{g}\right)-\psi\left(g\right),
            \\[1mm]\mathcal{C}\left(\rho, \bar{\rho}, g, \bar{g}\right)&=-2\rho^{-1}g^{-4}+2\bar{\rho}^{-1}\bar{g}^{-4}+2\rho g^2-2\bar{\rho}\bar{g}^2,
            \\[1mm]\mathcal{D}\left(\rho, \bar{\rho}, g, \bar{g}\right)&=\psi\left(g\right)-\psi\left(\bar{g}\right).
        \end{aligned}
        $$
        In terms of these functions, we can write $\Psi$ as
        $$\Psi=\mathcal{A}\mathcal{B}+\mathcal{C}\mathcal{D}.$$
        At the stationary solution, these functions satisfy
        \begin{equation}
            \label{Sub_functions}
            \left.\mathcal{A}\right|_{\left(\bar{\rho},\bar{g}\right)}=\left.\mathcal{B}\right|_{\left(\bar{\rho},\bar{g}\right)}=\left.\mathcal{C}\right|_{\left(\bar{\rho},\bar{g}\right)}=\left.\mathcal{D}\right|_{\left(\bar{\rho},\bar{g}\right)}=0.
        \end{equation}
        Their first derivatives satisfy
        \begin{equation}
            \label{Sub_functions_diff}
            \begin{aligned}
            \left.\partial_{\rho}\mathcal{A}\right|_{\left(\bar{\rho},\bar{g}\right)}&= a\gamma\bar{\rho}^{\gamma-1}+\bar{\rho}^{-2}\bar{g}^{-4},\quad&
            \left.\partial_{g}\mathcal{A}\right|_{\left(\bar{\rho},\bar{g}\right)}&= 4\bar{\rho}^{-1}\bar{g}^{-5},\\[1mm]
            \left.\partial_{\rho}\mathcal{B}\right|_{\left(\bar{\rho},\bar{g}\right)}&= \psi'\left(\bar{g}\right)\bar{g}^{4},\quad&
            \left.\partial_{g}\mathcal{B}\right|_{\left(\bar{\rho},\bar{g}\right)}&= -\psi''\left(\bar{g}\right)\left(1-\bar{\rho}\bar{g}^3\right)\bar{g}-\psi'\left(\bar{g}\right)\left(2-4\bar{\rho}\bar{g}^3\right),\\[1mm]
            \left.\partial_{\rho}\mathcal{C}\right|_{\left(\bar{\rho},\bar{g}\right)}&= 2\bar{\rho}^{-2}\bar{g}^{-4}+2\bar{g}^2,\quad&
            \left.\partial_{g}\mathcal{C}\right|_{\left(\bar{\rho},\bar{g}\right)}&= 8\bar{\rho}^{-1}\bar{g}^{-5}+4\bar{\rho}\bar{g},\\[1mm]
            \left.\partial_{\rho}\mathcal{D}\right|_{\left(\bar{\rho},\bar{g}\right)}&= 0,\quad&
            \left.\partial_{g}\mathcal{D}\right|_{\left(\bar{\rho},\bar{g}\right)}&= \psi'\left(\bar{g}\right).
            \end{aligned}
        \end{equation}
        It follows from \eqref{Sub_functions} and \eqref{Sub_functions_diff} that
        $$\left.\partial_{\rho}\Psi\right|_{\left(\bar{\rho},\bar{g}\right)}=\left.\partial_{g}\Psi\right|_{\left(\bar{\rho},\bar{g}\right)}=0.$$
        The second derivatives are given by
        \begin{equation}
            \label{Hessian_Psi}
            \begin{aligned}
                \left.\partial_{\rho}^2\Psi\right|_{\left(\bar{\rho},\bar{g}\right)}=&\,
                2\left(a\gamma\bar{\rho}^{\gamma-1}+\bar{\rho}^{-2}\bar{g}^{-4}\right)\bar{g}^{4}\psi'\left(\bar{g}\right)
                \\[1mm]=&\,2\theta^2(Z+1)\bar{g}^6\psi'\left(\bar{g}\right),
                \\[1mm]\left.\partial_{\rho}\partial_{g}\Psi\right|_{\left(\bar{\rho},\bar{g}\right)}=&-\left(a\gamma\bar{\rho}^{\gamma-1}+\bar{\rho}^{-2}\bar{g}^{-4}\right)\left(1-\bar{\rho}\bar{g}^3\right)\bar{g}\psi''\left(\bar{g}\right)
                \\[1mm]&+\left[-\left(a\gamma\bar{\rho}^{\gamma-1}+\bar{\rho}^{-2}\bar{g}^{-4}\right)\left(2-4\bar{\rho}\bar{g}^3\right)+4\bar{\rho}^{-1}\bar{g}^{-1}+2\left(\bar{\rho}^{-2}\bar{g}^{-4}+\bar{g}^2\right)\right]\psi'\left(\bar{g}\right)
                \\[1mm]=&-\theta(\theta-1)(Z+1)\psi''\left(\bar{g}\right)\bar{g}^3+\left(-2\theta^2Z+4\theta Z+8\theta+2\right)\bar{g}^2\psi'(\bar{g}),
                \\[1mm]\left.\partial_{g}^2\Psi\right|_{\left(\bar{\rho},\bar{g}\right)}=&-8\bar{\rho}^{-1}\bar{g}^{-4}\left(1-\bar{\rho}\bar{g}^3\right)\psi''\left(\bar{g}\right)+\left(32\bar{g}^{-2}+8\bar{\rho}\bar{g}\right)\psi'\left(\bar{g}\right)
                \\[1mm]=&-8\left(\theta-1\right)\bar{g}^{-1}\psi''\left(\bar{g}\right)+\left(32+8\theta^{-1}\right)\bar{g}^{-2}\psi'\left(\bar{g}\right).
            \end{aligned}
        \end{equation}
        Assume that $\psi'\left(\bar{g}\right)>0$ and set
        $\bar{g}\psi''\left(\bar{g}\right)=m\psi'\left(\bar{g}\right)$. The determinant of the Hessian
        of $\Psi$ with respect to $(\rho,g)$ at $(\bar{\rho},\bar{g})$ then satisfies
        $$
        \begin{aligned}
            &\left[\psi'\left(\bar{g}\right)\right]^{-2}\bar{g}^{-4}\det \left.\mathrm{Hess}\ \Psi\right|_{\left(\bar{\rho},\bar{g}\right)}\\[1mm]=&\left[-16\theta^2\left(\theta-1\right)m+64\theta^2+16\theta\right]\left(Z+1\right)-\left[-\theta\left(\theta-1\right)\left(Z+1\right)m-2\theta^2Z+4\theta Z+8\theta+2\right]^2.
        \end{aligned}
        $$
        Substituting the far-field values $\theta=1$ and $Z=a\gamma$ of the stationary solution, we see that
        the condition $\det \left.\mathrm{Hess}\ \Psi\right|_{\left(\bar{\rho},\bar{g}\right)}>0$
        requires
        $$80\left(a\gamma+1\right)-\left(2a\gamma+10\right)^2>0,$$
        which is equivalent to $5-2\sqrt{5}<a\gamma<5+2\sqrt{5}$. Thus, for arbitrary $a>0$, the Hessian
        $\left.\mathrm{Hess}\ \Psi\right|_{\left(\bar{\rho},\bar{g}\right)}$ may not be positive
        definite. Consequently, a pointwise bound on $\Psi$ alone cannot
        establish \eqref{Dissipation_positive} in general. To retain the pointwise argument, we follow
        the approach of subsection \ref{Basic_norm_subsec} and modify $\Psi$ by adding a correction term
        whose integral vanishes.

        Let $K=K(r)$ be a function of $r$ to be chosen below, and define
        \begin{equation}
            \label{Def_Phi}
            \Phi:=\partial_r\left[rK\left(g-\bar{g}\right)^2\right],
        \end{equation}
        so that the structural constrains give
        \begin{equation}
            \label{Reform_Phi}
                \Phi=K(g-\bar{g})^2+r\frac{\mathrm{d}K}{\mathrm{d}r}\left(g-\bar{g}\right)^2
                +2K(g-\bar{g})\left[(1-\rho g^3)g-(1-\bar{\rho}\bar{g}^3)\bar{g}\right].
        \end{equation}
        Provided that $K$ does not grow too rapidly with $r$, we have
        $$\int \Phi\,\mathrm{d}r=0.$$
        Setting $\tilde{\Psi}=\Psi+\Phi$,
        we obtain
        \begin{equation}
            \label{Modify_diss}
            \int\tilde{\Psi}\,\mathrm{d}r=\int\Psi\,\mathrm{d}r.
        \end{equation}
        Thus, if $\varepsilon_1$ is sufficiently small and $\tilde{\Psi}$ satisfies the pointwise bound
        \begin{equation}
            \label{Pointwise_ineq}
            \tilde{\Psi}\geq C^{-1}\left(\tilde{\rho}^2+\tilde{g}^2\right),
        \end{equation}
        with a constant $C$ independent of $r$, then \eqref{Dissipation_positive} follows.
        We now construct $\Phi$ so that \eqref{Pointwise_ineq} holds. For $\Phi$,
        direct differentiation gives
        $$\left.\partial_{\rho}\Phi\right|_{\left(\bar{\rho},\bar{g}\right)}=\left.\partial_{g}\Phi\right|_{\left(\bar{\rho},\bar{g}\right)}=0,$$
        and
        \begin{equation}
            \label{Hessian_Phi}
            \begin{aligned}
                \left.\partial_\rho^2\Phi\right|_{(\bar{\rho},\bar{g})}=&0,\\[1mm]
                \left.\partial_\rho\partial_g\Phi\right|_{(\bar{\rho},\bar{g})}=&-2K\bar{g}^4,\\[1mm]
                \left.\partial_g^2\Phi\right|_{(\bar{\rho},\bar{g})}=&2r\frac{\mathrm{d}K}{\mathrm{d}r}+6K-16\theta^{-1}K.
            \end{aligned}
        \end{equation}
        In view of \eqref{Hessian_Psi} and \eqref{Hessian_Phi}, we proceed as in
        subsection \ref{Basic_norm_subsec} and match the forms of $\Psi$ and $\Phi$ by setting $K$
        in the form
        \begin{equation}
            \label{Def_k}
            K=\bar{g}^{-2}\psi'\left(\bar{g}\right)k,
        \end{equation}
        where $k=k(\theta,Z)$ depends only on $\theta$ and $Z$. The
        boundedness of the stationary solution ensures that $K$ is uniformly bounded in $r$, which
        justifies \eqref{Modify_diss} by using (i) in lemma \ref{Integration_by_parts_lemma}.
        Using \eqref{Stationary_structure2}, \eqref{ODE_equations}, and \eqref{Diff_theta_Z}, we find
        that
        \begin{equation}
            \label{Diff_k}
            \begin{aligned}[b]
                \frac{\mathrm{d}K}{\mathrm{d}r}=&-2\bar{g}^{-3}\psi'\left(\bar{g}\right)\bar{g}'k+\bar{g}^{-2}\psi''\left(\bar{g}\right)\bar{g}'k+\bar{g}^{-2}\psi'\left(\bar{g}\right)\partial_{\theta}k \theta'+\bar{g}^{-2}\psi'\left(\bar{g}\right)\partial_{Z}k Z'
                \\[1mm]=&-2r^{-1}\bar{g}^{-2}\psi'\left(\bar{g}\right)\left(1-\bar{\rho}\bar{g}^3\right)k+r^{-1}\bar{g}^{-1}\psi''\left(\bar{g}\right)\left(1-\bar{\rho}\bar{g}^3\right)k
                \\[1mm]&-r^{-1}\bar{g}^{-2}\psi'\left(\bar{g}\right)\frac{\theta-1}{\theta^2\left(Z+1\right)}\left(3\theta Z+\theta+2\right)\theta\partial_{\theta}k
                \\[1mm]&+2r^{-1}\bar{g}^{-2}\psi'\left(\bar{g}\right)\frac{\theta-1}{\theta^2\left(Z+1\right)}\left[2\theta Z-\left(\gamma-1\right)\theta+\gamma+1\right]Z\partial_Z k.
            \end{aligned}
        \end{equation}
        Substituting \eqref{Def_k} and \eqref{Diff_k} into \eqref{Hessian_Phi} yields
        \begin{equation}
            \label{Hessian_Phi_k}
            \begin{aligned}
                \left.\partial_\rho^2\Phi\right|_{(\bar{\rho},\bar{g})}=\,&0, \qquad
                \left.\partial_\rho\partial_g\Phi\right|_{(\bar{\rho},\bar{g})}=-2\bar{g}^2\psi'\left(\bar{g}\right)k,\\[1mm]
                \left.\partial_g^2\Phi\right|_{(\bar{\rho},\bar{g})}=&
                \left(6-16\theta^{-1}\right)\bar{g}^{-2}\psi'\left(\bar{g}\right)k-4\bar{g}^{-2}\psi'\left(\bar{g}\right)\left(1-\theta^{-1}\right)k+2\bar{g}^{-1}\psi''\left(\bar{g}\right)\left(1-\theta^{-1}\right)k
                \\&-2\bar{g}^{-2}\psi'\left(\bar{g}\right)\frac{\theta-1}{\theta^2\left(Z+1\right)}\left(3\theta Z+\theta+2\right)\theta\partial_{\theta}k
                \\&+4\bar{g}^{-2}\psi'\left(\bar{g}\right)\frac{\theta-1}{\theta^2\left(Z+1\right)}\left[2\theta Z-\left(\gamma-1\right)\theta+\gamma+1\right]Z\partial_Z k.
            \end{aligned}
        \end{equation}

        Combining \eqref{Hessian_Psi} and \eqref{Hessian_Phi_k}, we find that the entries of the Hessian
        of $\tilde{\Psi}$ at $(\bar{\rho},\bar{g})$ are given by
        \begin{equation}
            \label{Hessian_Psi_compensate}
            \begin{aligned}
                \left.\partial_\rho^2\tilde{\Psi}\right|_{(\bar{\rho},\bar{g})}=&\,2\theta^2(Z+1)\bar{g}^6\psi'\left(\bar{g}\right),\\[1mm]
                \left.\partial_\rho\partial_g\tilde{\Psi}\right|_{(\bar{\rho},\bar{g})}
                =&\left[-m\theta\left(\theta-1\right)\left(Z+1\right)-2\theta^2 Z+4\theta Z+8\theta+2-2k\right]\bar{g}^2\psi'\left(\bar{g}\right),\\[1mm]
                \left.\partial_g^2\tilde{\Psi}\right|_{(\bar{\rho},\bar{g})}=&\Bigl[-8m\left(\theta-1\right)+32+8\theta^{-1}+\left(6-16\theta^{-1}\right)k-4\left(1-\theta^{-1}\right)k
                \\[1mm]&\quad +2m\left(1-\theta^{-1}\right)k-2\frac{\theta-1}{\theta^2\left(Z+1\right)}\left(3\theta Z+\theta+2\right)\theta\partial_{\theta}k
                \\[1mm]&\qquad +4\frac{\left(\theta-1\right)}{\theta^2\left(Z+1\right)}\left(2\theta Z-\left(\gamma-1\right)\theta+\gamma+1\right)Z\partial_Z k\Bigr]\bar{g}^{-2}\psi'\left(\bar{g}\right).
            \end{aligned}
        \end{equation}
        Define
        \begin{equation}
            \label{Define_F}
            \begin{aligned}[b]
            \mathcal{F}_{m,k}:=&-16m\theta^2\left(\theta-1\right)\left(Z+1\right)+16\theta\left(4\theta+1\right)\left(Z+1\right)+4\theta\left(\theta-6\right)\left(Z+1\right)k
            \\[1mm]&+4m\theta\left(\theta-1\right)\left(Z+1\right)k-4\left(\theta-1\right)\left(3\theta Z+\theta+2\right)\theta \partial_{\theta}k
            \\[1mm]&+8\left(\theta-1\right)\left[2\theta Z-\left(\gamma-1\right)\theta+\gamma+1\right]Z\partial_Z k
            \\[1mm]&-\left[-m\theta\left(\theta-1\right)\left(Z+1\right)-2\theta^2 Z+4\theta Z+8\theta+2-2k\right]^2,
            \end{aligned}
        \end{equation}
        so that
        $$\det \left.\mathrm{Hess}\ \tilde{\Psi}\right|_{\left(\bar{\rho},\bar{g}\right)}=\bar{g}^4\left[\psi'(\bar{g})\right]^2\mathcal{F}_{m,k}.$$
        To prove \eqref{Pointwise_ineq}, we choose $m$ and $k$ so that $\mathcal{F}_{m,k}>C^{-1}$,
        where $C$ is a positive constant independent of $r$. Guided by Lemma \ref{Construct_mk_lemma} in
        the appendix, we take $m=-1$ and seek $k(\theta,Z)$ in the form
        $$k(\theta,Z)=1+\alpha\theta-\frac{1}{2}\theta^2+\left(-\frac{3}{2}+\beta \theta\right)\theta Z.$$
        Substituting into \eqref{Define_F} and collecting like terms, we obtain
        \begin{equation}
            \label{Further_F}
            \mathcal{F}_{m,k}=\mathcal{F}_{m,k}^{(2)}Z^2+\mathcal{F}_{m,k}^{(1)}Z+\mathcal{F}_{m,k}^{(0)},
        \end{equation}
        where
        \begin{equation}
            \label{F_k012_2}
            \begin{aligned}
                \mathcal{F}_{m,k}^{(2)}=&\left(-4\beta^2-12\beta-1\right)\theta^4+\left(6+12\beta\right)\theta^3,
                \\[1mm]\mathcal{F}_{m,k}^{(1)}=&\left[16+8\left(1-\gamma\right)\beta\right]\theta^4
                +\left[-2-16\alpha+12\gamma+\left(16\gamma-8\alpha\right)\beta\right]\theta^3
                \\[1mm]&+\left[16\alpha-24\gamma+8\left(1-\gamma\right)\beta\right]\theta^2+\left(12\gamma-4\right)\theta,
                \\[1mm]\mathcal{F}_{m,k}^{(0)}=&\,2\left(1+2\alpha\right)\theta^3
                +\left(-9+4\alpha-4\alpha^2\right)\theta^2+4\left(2\alpha-1\right)\theta.
            \end{aligned}
        \end{equation}
        Taking $\alpha=\frac{3}{2}$ and $\beta=-\frac{1}{2}$, we obtain
        $\mathcal{F}_{m,k}^{(2)}=4\theta^4>0$ and
        $\mathcal{F}_{m,k}^{(0)}=4\theta\left(2\theta^2-3\theta+2\right)>0$. It remains to check the
        positivity of $\mathcal{F}_{m,k}^{(1)}$. Since $\gamma>1$, we have
        $$
        \begin{aligned}
            \mathcal{F}_{m,k}^{(1)}&=4\theta\left[(3+\gamma)\theta^3+(\gamma-5)\theta^2+(5-5\gamma)\theta+3\gamma-1\right]
            \\[1mm]&=4\theta\left[(\gamma-1)(\theta-1)^2(\theta+3)+2\left(\theta-1\right)^2(2\theta+1)+2\theta^2\right]>0.
        \end{aligned}
        $$
        Thus $\mathcal{F}_{m,k}>0$ for all $\theta$, $Z>0$. By the upper and lower bounds on the stationary
        solution in Lemma \ref{Existence_stationary_lemma}, the pair $(\theta, Z)$ lies in a fixed compact
        subset of $(0,\infty)\times(0,\infty)$. Hence, for $(\theta,Z)$ determined by the stationary solution,
        there exists a positive constant $C$ independent of $r$ such that $\mathcal{F}_{m,k}>C^{-1}$.
        This proves \eqref{Pointwise_ineq}.

        The preceding argument shows that if we choose
        $$k(\theta,Z)=1+\frac{3}{2}\theta-\frac{1}{2}\theta^2-\left(\frac{3}{2}+\frac{1}{2}\theta\right)\theta Z, \quad \psi(g)=\ln g,$$
        then \eqref{Pointwise_ineq} holds for sufficiently small $\varepsilon_1$.
        By \eqref{Modify_diss}, this implies \eqref{Dissipation_positive}.
        We substitute \eqref{Dissipation_positive} into \eqref{Dissipation_identity2} and choose
        $\delta$ sufficiently small. Integrating in time and using the structural conditions for the
        initial data, we obtain \eqref{Deformation_dissipation}.
    \end{proof}
    \subsection{\texorpdfstring{Derivative estimates for $u$}{Derivative estimates for u}}
    In this subsection, we estimate the first derivatives of $u$.
    \begin{lemma}
        \label{Velocity_derivation_lemma}
        If $\varepsilon_1$ is sufficiently small, then
            \begin{equation}
                \label{Velocity_derivation}
                \left\|r\partial_r u\right\|^2+\int_0^t \left\|r\partial_t u\right\|^2\,\mathrm{d}\tau\leq \delta \int_0^t \|r (\partial_r \tilde{\rho}, \partial_r \tilde{f}, \partial_r \tilde{g})\|^2\,\mathrm{d}\tau+C_{\delta}\left\|r\left(\rho_0-\bar{\rho}, u_0 \right)\right\|_{H^1}^2.
            \end{equation}
    \end{lemma}
    \begin{proof}
        Multiplying \eqref{Reform_eq2} by $r^2 \partial_t u$ and integrating over
        $(r_1,\infty)\times (0,t)$, we obtain
        \begin{equation}
            \label{Derivation1}
            \begin{aligned}[b]
                &\int_0^t\int r^2 \rho \left(\partial_t u\right)^2 \,\mathrm{d}r\mathrm{d}\tau
                \\[1mm]=&-\int_0^t\int r^2 \rho u \partial_r u \partial_t u \,\mathrm{d}r\mathrm{d}\tau-\int_0^t\int r^2 \partial_r \left(a\rho^{\gamma}-a\bar{\rho}^{\gamma}-fg^{-2}+\bar{f}\bar{g}^{-2}\right)\partial_t u\,\mathrm{d}r\mathrm{d}\tau
                \\[1mm]&+\int_0^t\int 2 r\left(fg^{-2}-\bar{f}\bar{g}^{-2}-f^{-1}+\bar{f}^{-1}\right)\partial_t u\,\mathrm{d}r\mathrm{d}\tau+\nu \int_0^t\int r^2 \partial_r \left[r^{-2}\partial_r \left(r^2 u\right)\right]\partial_t u\,\mathrm{d}r\mathrm{d}\tau
                \\[1mm]\triangleq&\, J_1+J_2+J_3+J_4.
            \end{aligned}
        \end{equation}
        For $J_1$, Cauchy's inequality gives
        \begin{equation}
            \label{J_1}
            J_1\leq \frac{1}{4}\int_0^t\int r^2 \rho \left(\partial_t u\right)^2 \,\mathrm{d}r\mathrm{d}\tau+C\int_0^t\left\|r\partial_r u\right\|^2\mathrm{d}\tau.
        \end{equation}
        For $J_2$, integrating by parts and using the boundary condition $u(r_1,t)=0$, we obtain
        \begin{equation}
            \label{J_2}
            \begin{aligned}[b]
                J_2=&\int_0^t\int 2r \left(a\rho^{\gamma}-a\bar{\rho}^{\gamma}-fg^{-2}+\bar{f}\bar{g}^{-2}\right)\partial_t u\,\mathrm{d}r\mathrm{d}\tau-\int_0^t\int r^2\partial_t\left(a\rho^{\gamma}-fg^{-2}\right)\partial_r u\,\mathrm{d}r\mathrm{d}\tau
                \\[1mm]&+\left.\int r^2 \left(a\rho^{\gamma}-a\bar{\rho}^{\gamma}-fg^{-2}+\bar{f}\bar{g}^{-2}\right) \partial_r u(\tau)\,\mathrm{d}r\right|_0^t
                \\[1mm]\leq&\, \frac{1}{4}\int_0^t\int r^2 \rho \left(\partial_t u\right)^2 \,\mathrm{d}r\mathrm{d}\tau+C\int_0^t\|(\tilde{\rho}, \tilde{f}, \tilde{g})\|^2\,\mathrm{d}\tau+\frac{\nu}{4}\left\|r\partial_r u\right\|^2+C\left\|rW\right\|^2
                \\[1mm]&+C\int_0^t\int r^2 \left(\left|\partial_t \rho\right|+\left|\partial_t f\right|+\left|\partial_t g\right|\right)\left|\partial_r u\right|\,\mathrm{d}r\mathrm{d}\tau
                +C\left\|r\left(\rho_0-\bar{\rho}, u_0\right)\right\|_{H^1}^2.
            \end{aligned}
        \end{equation}
        Since
        $$
        \begin{aligned}
            \partial_t \rho&=-\left(2r^{-1}\rho+\partial_r \bar{\rho}\right)u-u\partial_r \tilde{\rho}-\rho \partial_r u,
            \\[1mm]\partial_t f&=f\partial_r u-\partial_r \bar{f} u-u\partial_r \tilde{f},
            \\[1mm]\partial_t g&=r^{-1}g u - \partial_r \bar{g} u- u\partial_r \tilde{g},
        \end{aligned}
        $$
        we have
        \begin{equation}
            \label{J_21}
            \begin{aligned}[b]
                &\int_0^t\int r^2 \left(\left|\partial_t \rho\right|+\left|\partial_t f\right|+\left|\partial_t g\right|\right)\left|\partial_r u\right|\,\mathrm{d}r\mathrm{d}\tau
                \\[1mm]\leq&\, C\int_0^t\int r^2\left(\left|r^{-1}u\right|+\left|\partial_r u\right|+\left|u\right|\left|(\partial_r \tilde{\rho}, \partial_r \tilde{f}, \partial_r \tilde{g})\right|\right)\left|\partial_r u\right|\,\mathrm{d}r\mathrm{d}\tau \\[1mm]
                \leq&\, C_{\delta} \int_0^t\left\|\left(r \partial_r u, u\right)\right\|^2\,\mathrm{d}\tau+\delta
                \int_0^t\|r(\partial_r \tilde{\rho}, \partial_r \tilde{f}, \partial_r \tilde{g})\|^2\,\mathrm{d}\tau.
            \end{aligned}
        \end{equation}
        Combining \eqref{J_2} and \eqref{J_21} and applying \eqref{Basic_norm5}
        and \eqref{Deformation_dissipation}, we obtain
        \begin{equation}
            \label{J_22}
            \begin{aligned}[b]
                J_2\leq&\,\frac{1}{4}\int_0^t\int r^2 \rho \left(\partial_t u\right)^2 \,\mathrm{d}r\mathrm{d}\tau+\frac{\nu}{4}\left\|r\partial_r u\right\|^2+\delta
                \int_0^t\|r(\partial_r \tilde{\rho}, \partial_r \tilde{f}, \partial_r \tilde{g})\|^2\,\mathrm{d}\tau
                +C_{\delta}\left\|r\left(\rho_0-\bar{\rho}, u_0\right)\right\|_{H^1}^2.
            \end{aligned}
        \end{equation}
        For $J_3$, Cauchy's inequality yields
        \begin{equation}
            \label{J_3}
            \begin{aligned}[b]
                J_3&\leq C\int_0^t\int r\left(|\tilde{f}|+|\tilde{g}|\right)\left|\partial_t u\right|\,\mathrm{d}r\mathrm{d}\tau
                \\[1mm]&\leq \frac{1}{4}\int_0^t\int r^2 \rho \left(\partial_t u\right)^2 \,\mathrm{d}r\mathrm{d}\tau+C\int_0^t\|(\tilde{f}, \tilde{g})\|^2\,\mathrm{d}\tau
                \leq \frac{1}{4}\int_0^t\int r^2 \rho \left(\partial_t u\right)^2 \,\mathrm{d}r\mathrm{d}\tau+C\left\|r\left(\rho_0-\bar{\rho},u_0\right)\right\|^2.
            \end{aligned}
        \end{equation}
        For $J_4$, integration by parts in space and time together with \eqref{Dissipation} gives
        \begin{equation}
            \label{J_4}
            \begin{aligned}[b]
                J_4=&-\frac{\nu}{2}\left.\int r^{-2}\left[\partial_r\left(r^2u\right)\right]^2(\tau)\,\mathrm{d}r\right|_0^t
                \\[1mm]\leq&-\frac{\nu}{2}\int r^{-2}\left[\partial_r\left(r^2u\right)\right]^2\,\mathrm{d}r+C\left\|\partial_r\left(ru_0\right)\right\|^2
                =-\frac{\nu}{2}\left\|r\partial_ru\right\|^2-\nu \left\|u\right\|^2+C\left\|\partial_r\left(ru_0\right)\right\|^2.
            \end{aligned}
        \end{equation}
        Combining \eqref{Derivation1}--\eqref{J_4} proves \eqref{Velocity_derivation}.
    \end{proof}

    \subsection{\texorpdfstring{Derivative estimates for $\tilde{\rho}$, $\tilde{f}$, and $\tilde{g}$}{Derivative estimates for the density and deformation perturbations}}
    We now estimate the first derivatives of $\tilde{\rho}$, $\tilde{f}$, and $\tilde{g}$.
    \begin{lemma}
        \label{Density_derivation_lemma}
        If $\varepsilon_1$ is sufficiently small, then
            \begin{equation}
                \label{Density_derivation}
                \begin{aligned}[b]
                    &\|r(\partial_r \tilde{\rho}, \partial_r \tilde{f}, \partial_r \tilde{g})\|^2+\int_0^t \|r(\partial_r \tilde{\rho}, \partial_r \tilde{f}, \partial_r \tilde{g})\|^2\,\mathrm{d}\tau
                    \leq\, C\int_0^t \left\|r\partial_t u\right\|^2\,\mathrm{d}\tau+C\left\|r\left(\rho_0-\bar{\rho}, u_0\right)\right\|_{H^1}^2.
                \end{aligned}
            \end{equation}
    \end{lemma}
    \begin{proof}
        Lemma \ref{Existence_stationary_lemma} gives the spatial decay
        estimates \eqref{Stationary_spatial_decay}, which imply that
        \begin{equation}
            \label{Stationary_derivative_bound}
            \left|r\partial_r\bar{\rho}\right|+\left|r\partial_r\bar f\right|+\left|r\partial_r\bar{g}\right|
            +\left|r^2\partial_r^2\bar{\rho}\right|\leq C.
        \end{equation}
        Using \eqref{Stationary_derivative_bound} and the structural constrains, we obtain
        \begin{equation}
            \label{g_derivation}
            \left|r\partial_r\tilde{g}\right|
            =\left|g\left(1-\rho g^3\right)-\bar{g}\left(1-\bar{\rho}\bar{g}^3\right)\right|\leq C\left|\left(\tilde{\rho}, \tilde{g}\right)\right|.
        \end{equation}
        The corresponding estimate for the radial deformation is
        \begin{equation}
            \label{f_derivation}
            \begin{aligned}[b]
                |r\partial_r\tilde{f}|&=r\left|\partial_r\left(\rho^{-1}g^{-2}-\bar{\rho}^{-1}\bar{g}^{-2}\right)\right|
                \\[1mm]&=r\left|-\rho^{-2}g^{-2}\partial_r\tilde{\rho}
                -2\rho^{-1}g^{-3}\partial_r\tilde{g}
                -\left(\rho^{-2}g^{-2}-\bar{\rho}^{-2}\bar{g}^{-2}\right)\partial_r\bar{\rho}
                -2\left(\rho^{-1}g^{-3}-\bar{\rho}^{-1}\bar{g}^{-3}\right)\partial_r\bar{g}\right|
                \\[1mm]&\leq C\left|r\partial_r \tilde{\rho}\right|+C\left|r\partial_r \tilde{g}\right|+C\left|\left(\tilde{\rho}, \tilde{g}\right)\right|
                \leq C\left|r\partial_r \tilde{\rho}\right|+C\left|\left(\tilde{\rho}, \tilde{g}\right)\right|.
            \end{aligned}
        \end{equation}
        In view of \eqref{g_derivation} and \eqref{f_derivation} together with
        Lemmas \ref{Basic_norm_lemma} and \ref{Deformation_dissipation_lemma}, it suffices to establish
        the estimate
        \begin{equation}
            \label{Density_derivation2}
                \left\|r\partial_r \tilde{\rho}\right\|^2+\int_0^t \left\|r\partial_r \tilde{\rho}\right\|^2\,\mathrm{d}\tau
                \leq C\int_0^t \left\|r\partial_t u\right\|^2\,\mathrm{d}\tau+C\left\|r\left(\rho_0-\bar{\rho}, u_0\right)\right\|_{H^1}^2,
        \end{equation}
        from which \eqref{Density_derivation} follows.

        Multiplying \eqref{Reform_eq2} by $r^2 \partial_r \tilde{\rho}$ and integrating over
        $(r_1, \infty)\times (0,t)$, we obtain
        \begin{equation}
            \label{Density_derivation3}
            \begin{aligned}[b]
                0=&\int_0^t \int r^2\rho \partial_t u\partial_r \tilde{\rho}\,\mathrm{d}r\mathrm{d}\tau+\int_0^t \int r^2\rho u\partial_r u\partial_r \tilde{\rho}\,\mathrm{d}r\mathrm{d}\tau
                \\[1mm]&+\int_0^t \int r^2\partial_r\left(a\rho^{\gamma}-a\bar{\rho}^{\gamma}-fg^{-2}+\bar{f}\bar{g}^{-2}\right)\partial_r \tilde{\rho}\,\mathrm{d}r\mathrm{d}\tau
                \\[1mm]&-2\int_0^t \int r\left(fg^{-2}-\bar{f}\bar{g}^{-2}-f^{-1}+\bar{f}^{-1}\right)\partial_r\tilde{\rho}\,\mathrm{d}r\mathrm{d}\tau
                \\[1mm]&-\nu\int_0^t \int r^2\partial_r\left[r^{-2}\partial_r\left(r^2 u\right)\right]\partial_r \tilde{\rho}\,\mathrm{d}r\mathrm{d}\tau
                \triangleq K_1+K_2+K_3+K_4+K_5.
            \end{aligned}
        \end{equation}
        For $K_1$ and $K_2$, Cauchy's inequality gives
        \begin{equation}
            \label{K_12}
            |K_1|+|K_2|\leq\delta\int_0^t\left\|r\partial_r\tilde{\rho}\right\|^2\,\mathrm{d}\tau
            +C_{\delta}\int_0^t\left(\left\|r\partial_tu\right\|^2+\left\|r\partial_ru\right\|^2\right)\,\mathrm{d}\tau.
        \end{equation}
        To estimate $K_3$, we use the structural constrains to write
        \begin{equation}
            \label{K_3_expansion}
            \begin{aligned}[b]
                \partial_r\left(a\rho^{\gamma}-a\bar{\rho}^{\gamma}-fg^{-2}+\bar f\bar g^{-2}\right)
                =&\,\left(a\gamma\rho^{\gamma-1}+\rho^{-2}g^{-4}\right)\partial_r\tilde{\rho}
                +4\rho^{-1}g^{-5}\partial_r\tilde g
                \\[1mm]&+\left[a\gamma\left(\rho^{\gamma-1}-\bar\rho^{\gamma-1}\right)
                +\rho^{-2}g^{-4}-\bar\rho^{-2}\bar g^{-4}\right]\partial_r\bar\rho
                \\[1mm]&+4\left(\rho^{-1}g^{-5}-\bar\rho^{-1}\bar g^{-5}\right)\partial_r\bar g.
            \end{aligned}
        \end{equation}
        Thus, by \eqref{Stationary_derivative_bound}, \eqref{g_derivation}, and Cauchy's inequality,
        \begin{equation}
            \label{K_3}
            \begin{aligned}[b]
                K_3&\geq\frac12\int_0^t\int r^2
                \left(a\gamma\rho^{\gamma-1}+\rho^{-2}g^{-4}\right)
                \left(\partial_r\tilde\rho\right)^2\,\mathrm{d}r\mathrm{d}\tau
                -C\int_0^t\left\|\left(\tilde\rho,\tilde g\right)\right\|^2\,\mathrm{d}\tau
                \\[1mm]&\geq C^{-1}\int_0^t\left\|r\partial_r\tilde\rho\right\|^2\,\mathrm{d}\tau
                -C\int_0^t\left\|\left(\tilde\rho,\tilde g\right)\right\|^2\,\mathrm{d}\tau.
            \end{aligned}
        \end{equation}
        For $K_4$, Cauchy's inequality gives
        \begin{equation}
            \label{K_4}
                |K_4|\leq C\int_0^t\int r\left(|\tilde f|+|\tilde g|\right)
                \left|\partial_r\tilde\rho\right|\,\mathrm{d}r\mathrm{d}\tau
                \leq\delta\int_0^t\left\|r\partial_r\tilde\rho\right\|^2\,\mathrm{d}\tau
                +C_{\delta}\int_0^t\|(\tilde f,\tilde g)\|^2\,\mathrm{d}\tau.
        \end{equation}
        The continuity equation $\eqref{Symmetric_equation}_1$ implies that
        \begin{equation}
            \label{K_5_1}
            -\rho\partial_r\left[r^{-2}\partial_r(r^2 u)\right]=\partial_t \partial_r \tilde{\rho}+u\partial_r^2\tilde{\rho}+2\left(\partial_r u+r^{-1}u\right)\partial_r \tilde{\rho}+2\left(\partial_r u+r^{-1}u\right)\partial_r \bar{\rho}+u\partial_r^2 \bar{\rho},
        \end{equation}
        and
        \begin{equation}
            \label{K_5_2}
            \partial_t\left(\frac{r^2}{\rho}\right)+\partial_r\left(\frac{r^2 u}{\rho}\right)=-\frac{r^2}{\rho^2}\partial_t \rho+\partial_r\left(\frac{r^2 u}{\rho}\right)=\frac{2}{\rho}\partial_r\left(r^2 u\right).
        \end{equation}
        Multiplying \eqref{K_5_1} by $\nu\frac{r^2}{\rho}\partial_r \tilde{\rho}$ and
        using \eqref{K_5_2}, we obtain
        \begin{equation}
            \label{K_5_3}
            \begin{aligned}[b]
                -\nu r^2\partial_r\left[r^{-2}\partial_r(r^2 u)\right]\partial_r \tilde{\rho}=&\,\frac{\nu r^2}{\rho}\partial_r \tilde{\rho}\left(\partial_t\partial_r \tilde{\rho}+u\partial_r^2\tilde{\rho}\right)+\frac{2\nu r^2}{\rho}\left(\partial_r u+r^{-1}u\right)(\partial_r \tilde{\rho})^2
                \\[1mm]&+\frac{2\nu r^2}{\rho}\left(\partial_r u+r^{-1}u\right)\partial_r \bar{\rho}\partial_r \tilde{\rho}+\frac{\nu r^2 u}{\rho}\partial_r^2\bar{\rho}\partial_r \tilde{\rho}
                \\[1mm]=&\,\partial_t\left[\frac{\nu r^2}{2\rho}\left(\partial_r\tilde{\rho}\right)^2\right]+\partial_r\left[\frac{\nu r^2}{2\rho}u \left(\partial_r \tilde{\rho}\right)^2\right]+\frac{\nu r^2}{\rho}\partial_r u\left(\partial_r \tilde{\rho}\right)^2
                \\[1mm]&+\frac{2\nu r^2}{\rho}\left(\partial_r u+r^{-1}u\right)\partial_r \bar{\rho}\partial_r \tilde{\rho}+\frac{\nu r^2 u}{\rho}\partial_r^2\bar{\rho}\partial_r \tilde{\rho}.
            \end{aligned}
        \end{equation}
        To estimate $K_5$, we integrate \eqref{K_5_3} and obtain
        \begin{equation}
            \label{K_5_4}
            \begin{aligned}[b]
                K_5=&\,\frac{\nu}{2}\left.\int\frac{r^2}{\rho}
                \left(\partial_r\tilde\rho\right)^2(\tau)\,\mathrm{d}r\right|_0^t
                +\nu\int_0^t\int\left[\frac{r^2}{\rho}\partial_r u\left(\partial_r \tilde{\rho}\right)^2+\frac{2r^2}{\rho}\left(\partial_r u+r^{-1}u\right)\partial_r \bar{\rho}\partial_r \tilde{\rho}+\frac{r^2 u}{\rho}\partial_r^2 \bar{\rho}\partial_r\tilde{\rho}\right]\,\mathrm{d}r\mathrm{d}\tau
                \\[1mm]\geq&\,\frac{\nu}{2}\left.\int\frac{r^2}{\rho}
                \left(\partial_r\tilde\rho\right)^2(\tau)\,\mathrm{d}r\right|_0^t
                -C\int_0^t\int r^2\left|\partial_ru\right|
                \left(\partial_r\tilde\rho\right)^2\,\mathrm{d}r\mathrm{d}\tau
                \\[1mm]&-C\int_0^t\int \left(r^2\left|\partial_r^2\bar{\rho}\right|\left|u\right|+r\left|\partial_r\bar{\rho}\right|\left|u\right|+r^2\left|\partial_r\bar{\rho}\right|\left|\partial_r u\right|\right)\left|\partial_r \tilde{\rho}\right|\,\mathrm{d}r\mathrm{d}\tau
                \\[1mm]\triangleq&\, \frac{\nu}{2}\left.\int\frac{r^2}{\rho}
                \left(\partial_r\tilde\rho\right)^2(\tau)\,\mathrm{d}r\right|_0^t
                -K_{51}-K_{52}.
            \end{aligned}
        \end{equation}
        The momentum equation \eqref{Reform_eq2}, the expansion \eqref{K_3_expansion}, and the
        estimate \eqref{g_derivation} yield
        \begin{equation}
            \label{K_5_5}
            \begin{aligned}[b]
                \left\|r\partial_r^2u\right\|
                &\leq C\left(\left\|r\partial_tu\right\|
                +\|u\|_{L^{\infty}}\left\|r\partial_ru\right\|
                +\left\|r\partial_r\tilde\rho\right\|
                +\left\|\left(\tilde\rho,\tilde f,\tilde g\right)\right\|
                +\left\|\partial_ru\right\|+\left\|r^{-1}u\right\|\right)
                \\[1mm]&\leq C\left(\left\|r\partial_tu\right\|
                +\left\|r\partial_r\tilde\rho\right\|
                +\left\|r\partial_ru\right\|+\|W\|\right).
            \end{aligned}
        \end{equation}
        The Sobolev's embedding gives
        \begin{equation}
            \label{K_5_6}
                \left\|\partial_ru\right\|_{L^{\infty}}
                \leq C\left(\left\|\partial_ru\right\|+\left\|\partial_r^2u\right\|\right)
                \leq C\left(\left\|r\partial_tu\right\|
                +\left\|r\partial_r\tilde\rho\right\|
                +\left\|r\partial_ru\right\|+\|W\|\right),
        \end{equation}
        and hence
        \begin{equation}
            \label{K_51}
            \begin{aligned}[b]
                K_{51}&\leq C\int_0^t\left\|\partial_ru\right\|_{L^{\infty}}
                \left\|r\partial_r\tilde\rho\right\|^2\,\mathrm{d}\tau
                \\[1mm]&\leq C\varepsilon_1\int_0^t
                \left(\left\|r\partial_tu\right\|^2
                +\left\|r\partial_r\tilde\rho\right\|^2
                +\left\|r\partial_ru\right\|^2+\|W\|^2\right)\,\mathrm{d}\tau.
            \end{aligned}
        \end{equation}
        Using \eqref{Stationary_derivative_bound}, we also obtain
        \begin{equation}
            \label{K_52}
                K_{52}\leq \delta\int_0^t\left\|r\partial_r\tilde\rho\right\|^2\,\mathrm{d}\tau
                +C_{\delta}\int_0^t\left\|\left(r\partial_ru,u\right)\right\|^2\,\mathrm{d}\tau.
        \end{equation}
        Combining these bounds with \eqref{Basic_norm5} and \eqref{Deformation_dissipation}, we obtain
        \begin{equation}
            \label{K_5}
            \begin{aligned}[b]
                K_5\geq&\,\frac{\nu}{2}\int\frac{r^2}{\rho}\left(\partial_r\tilde\rho\right)^2\,\mathrm{d}r
                -\left(\delta+C\varepsilon_1\right)\int_0^t\left\|r\partial_r\tilde\rho\right\|^2\,\mathrm{d}\tau
                \\[1mm]&-C\varepsilon_1\int_0^t\left\|r\partial_tu\right\|^2\,\mathrm{d}\tau
                -C_{\delta}\left\|r\left(\rho_0-\bar\rho,u_0\right)\right\|_{H^1}^2.
            \end{aligned}
        \end{equation}
        We substitute \eqref{K_12}, \eqref{K_3}, \eqref{K_4}, and \eqref{K_5}
        into \eqref{Density_derivation3}
        and use \eqref{Basic_norm5}, \eqref{Deformation_dissipation}, fix
        $\delta>0$ sufficiently small
        and then choose $\varepsilon_1$ sufficiently small. This gives \eqref{Density_derivation2} and
        proves \eqref{Density_derivation}.
    \end{proof}
    \subsection{Asymptotic stability}
    We multiply \eqref{Velocity_derivation} by a sufficiently large constant and add the result
    to \eqref{Density_derivation}. Choosing $\delta$ sufficiently small and using \eqref{Basic_norm5}
    and \eqref{Deformation_dissipation} together with system \eqref{Symmetric_equation}, we obtain
    \begin{equation}
        \label{Final_estimate}
        \begin{aligned}[b]
            &\left\|rW\right\|_{H^1}^2+\int_0^t
            \left(\left\|W\right\|^2+\left\|r\partial_r W\right\|^2
            +\left\|r\partial_t W\right\|^2+\left\|r\partial_r^2 u\right\|^2\right)\,\mathrm{d}\tau
            \\[1mm]\leq&C\left\|r(\rho_0-\bar\rho,u_0)\right\|_{H^1}^2.
        \end{aligned}
    \end{equation}
    If $\left\|r(\rho_0-\bar\rho,u_0)\right\|_{H^1}$ is sufficiently small, this estimate closes the \textit{a
    priori} bound $\left\|rW\right\|_{H^1}\leq \varepsilon_1$. A standard continuity argument then
    establishes global existence for the perturbation $W$.

    We next prove asymptotic stability in the weighted $L^\infty$ norm. We differentiate the continuity
    equation with respect to $r$
    and use the boundary condition $u(r_1,t)=0$ and the decay estimates for the stationary solution. Standard
    energy estimates then yield
    \begin{equation}
        \label{Asymptotic_energy_variation}
        \begin{aligned}[b]
            &\left|\frac{\mathrm{d}}{\mathrm{d}t}\|W\|^2\right|
            +\left|\frac{\mathrm{d}}{\mathrm{d}t}\|r\partial_r\tilde\rho\|^2\right|
            +\left|\frac{\mathrm{d}}{\mathrm{d}t}\|r\partial_ru\|^2\right|
            \\[1mm]\leq&\,C\left(\|W\|^2+\|r\partial_rW\|^2
            +\|r\partial_tW\|^2+\|r\partial_r^2u\|^2\right)
            +C\|\partial_ru\|_{L^\infty}\|r\partial_r\tilde\rho\|^2.
        \end{aligned}
    \end{equation}
    By \eqref{Final_estimate}, \eqref{K_5_6}, and Cauchy's inequality,
    the right-hand side is integrable on $(0,\infty)$. Together with the dissipation estimate
    in \eqref{Final_estimate}, this shows that
    $\|W\|^2$, $\|r\partial_r\tilde\rho\|^2$, and $\|r\partial_ru\|^2$,
    viewed as functions of time, all belong to $W^{1,1}(0,\infty)$ and hence tend to zero as
    $t\to\infty$.
    The inequalities \eqref{g_derivation} and \eqref{f_derivation} then give
    \begin{equation}
        \label{Asymptotic_gradient_limit}
        \lim_{t\to\infty}\left(\|W(t)\|+\|r\partial_rW(t)\|\right)=0.
    \end{equation}
    Finally, the Sobolev's inequality, the identity $\partial_r(rW)=W+r\partial_rW$,
    and the uniform bound on $\|rW\|$ in \eqref{Final_estimate} yield
    \begin{equation}
        \label{Weighted_asymptotic_stability}
        \begin{aligned}[b]
            \|rW(t)\|_{L^\infty}^2
            &\leq 2\|rW(t)\|\,\|\partial_r(rW)(t)\|
            \\[1mm]&\leq C\left(\|W(t)\|+\|r\partial_rW(t)\|\right)\longrightarrow0,
            \qquad t\to\infty.
        \end{aligned}
    \end{equation}
    This proves \eqref{Main_asymptotic_limit}.
    \appendix
        \section{\texorpdfstring{Construction of $m$ and $k$}{Construction of m and k}}
            \label{Sec_Appendix2}
            \begin{lemma}
                \label{Construct_mk_lemma}
                Suppose that $k(\theta,Z)$ is a polynomial in $\theta$ and $Z$ and that
                $\mathcal{F}_{m,k}>0$ for all $\theta$, $Z>0$, where $\mathcal{F}_{m,k}$ is defined
                in \eqref{Define_F}. Then $m=-1$ and $k$ must have the form
                $$k(\theta,Z)=1+\alpha\theta-\frac{1}{2}\theta^2+\left(-\frac{3}{2}+\beta \theta\right)\theta Z,$$
                where $\alpha$ and $\beta$ are constants to be determined.
            \end{lemma}
            \begin{proof}
                Recall that $\mathcal{F}_{m,k}$ is defined by
                $$
                    \begin{aligned}
                    \mathcal{F}_{m,k}:=&-16m\theta^2\left(\theta-1\right)\left(Z+1\right)+16\theta\left(4\theta+1\right)\left(Z+1\right)+4\theta\left(\theta-6\right)\left(Z+1\right)k
                    \\[1mm]&+4m\theta\left(\theta-1\right)\left(Z+1\right)k-4\left(\theta-1\right)\left(3\theta Z+\theta+2\right)\theta \partial_{\theta}k
                    \\[1mm]&+8\left(\theta-1\right)\left[2\theta Z-\left(\gamma-1\right)\theta+\gamma+1\right]Z\partial_Z k
                    \\[1mm]&-\left[-m\theta\left(\theta-1\right)\left(Z+1\right)-2\theta^2 Z+4\theta Z+8\theta+2-2k\right]^2.
                    \end{aligned}
                $$
                If $k$ has degree at least $2$ in $Z$, the leading term of $\mathcal{F}_{m,k}$ in $Z$
                comes from $-4k^2$. Thus, for some sufficiently large $Z$, we have
                $\mathcal{F}_{m,k}<0$. Likewise, if $k$ has degree at least $3$ in $\theta$, the leading
                term of $\mathcal{F}_{m,k}$ in $\theta$ again comes from $-4k^2$, which precludes
                $\mathcal{F}_{m,k}>0$ for all positive values of the variables.
                Thus any admissible polynomial $k$ has degree at most one in $Z$ and at most two in
                $\theta$. We may therefore write
                $$k(\theta,Z)=k_1(\theta)+k_2(\theta)Z, \qquad k_1(\theta)=\alpha_1+\alpha_2\theta+\alpha_3\theta^2, \qquad k_2(\theta)=\beta_1+\beta_2\theta+\beta_3\theta^2.$$
                With this choice, the constant term of $\mathcal{F}_{m,k}$ as a polynomial in $\theta$
                is
                $$-8\left(\gamma+1\right)\beta_1 Z-\left(2-2\alpha_1-2\beta_1 Z\right)^2.$$
                Considering the limiting case $\theta=0$ gives $\alpha_1=1$ and $\beta_1=0$.
                With $\alpha_1=1$ and $\beta_1=0$, consider the coefficient of the quadratic term of
                $\mathcal{F}_{m,k}$ in $Z$. The coefficient of the lowest power of $\theta$ in this
                expression is $-(m+4)^2-12\beta_2-4\beta_2^2$. In the term independent of $Z$, the
                coefficient of the highest power of $\theta$ is $-m^2-4\alpha_3-4\alpha_3^2$. By
                considering $\theta \to 0$ for large $Z$ and $\theta \to \infty$ for small $Z$,
                respectively, we obtain
                $$-(m+4)^2-12\beta_2-4\beta_2^2\geq 0, \qquad -m^2-4\alpha_3-4\alpha_3^2\geq 0,$$
                which have the unique real solution $m=-1$, $\alpha_3=-\frac{1}{2}$, and
                $\beta_2=-\frac{3}{2}$. Setting $\alpha_2=\alpha$ and $\beta_3=\beta$, we obtain
                $$k(\theta,Z)=1+\alpha\theta-\frac{1}{2}\theta^2+\left(-\frac{3}{2}+\beta \theta\right)\theta Z.$$
            \end{proof}
            \par\medskip\begingroup\small

    \noindent\textbf{Acknowledgments.}
    The first author is supported by the Basic and Applied Basic Research Foundation of Guangdong
    Province (No. 2026A1515012081) and the National Natural Science Foundation of China (No. 12571233).
    The second author is supported by the Basic and Applied Basic Research Foundation of Guangdong
    Province (No. 2026A1515010740) and the National Natural Science Foundation of China (No. 12371203).
    The third author is supported by the National Natural Science Foundation of China (No. 12571233) and
    the Basic and Applied Basic Research Foundation of Guangdong Province (No. 2026A1515012081).

   \smallskip

\noindent\textbf{Data availability.} No datasets were generated or analyzed for this study.

\smallskip

\noindent\textbf{Conflicts of interest.} The authors declare that they have no conflicts of interest.
\vspace{6mm}
    \pdfbookmark[1]{References}{references}


\begin{thebibliography}{99}
        \bibitem{Bai_Zhang}Y. Bai and T. Zhang, The pointwise estimates of solutions for the 3D compressible viscoelastic fluids, \textit{J. Differential Equations}, {\bf 356} (2023), 336--374.

        \bibitem{Chen_Wu}Q. Chen and G.C. Wu, The 3D compressible viscoelastic fluid in a bounded domain, \textit{Commun. Math. Sci.}, {\bf 16} (2018), no.~5, 1303--1323.

        \bibitem{Deng_Wang_Yang}J.L. Deng, Y. Wang and J.Q. Yang, Decay estimates for the compressible viscoelastic equations in an exterior domain, arXiv:2506.07215.

        \bibitem{Han_Zi}B. Han and R.Z. Zi, Dispersive effect and global well-posedness of the compressible viscoelastic fluids, \textit{J. Differential Equations}, {\bf 269} (2020), no.~11, 9254--9296.

        \bibitem{Hu_Wang}X.P. Hu and D.H. Wang, Global existence for the multi-dimensional compressible viscoelastic flows, \textit{J. Differential Equations}, {\bf 250} (2011), no.~2, 1200--1231.

        \bibitem{Hu_Wang2}X.P. Hu and D.H. Wang, The initial-boundary value problem for the compressible viscoelastic flows, \textit{Discrete Contin. Dyn. Syst.}, {\bf 35} (2015), no.~3, 917--934.

        \bibitem{Hu_Wu}X.P. Hu and G.C. Wu, Global existence and optimal decay rates for three-dimensional compressible viscoelastic flows, \textit{SIAM J. Math. Anal.}, {\bf 45} (2013), no.~5, 2815--2833.

        \bibitem{Huang_Nishibata}Y.C. Huang and S. Nishibata, Asymptotic stability of 3D out-flowing compressible viscous fluid under non-spherical perturbation, \textit{J. Differential Equations}, {\bf 466} (2026), Paper No. 114316, 31 pp.

        \bibitem{Huang_Nishibata2}Y.C. Huang and S. Nishibata, Large-time behaviour of the spherically symmetric solution to an outflow problem for isentropic model of compressible viscous fluid, arXiv:2308.10206.

        \bibitem{Huang_Liu_Zhu2}Y.F. Huang, Q.Q. Liu and C.J. Zhu, Global classical solutions for 3D compressible viscoelastic fluids with large spherically symmetric data, preprint.

        \bibitem{Huang_Liu_Zhu3}Y.F. Huang, Q.Q. Liu and C.J. Zhu, Global stability of stationary solutions under large perturbations for a one-dimensional compressible viscoelastic model with density-dependent viscosity, preprint.

        \bibitem{Huang_Liu_Zhu}Y.F. Huang, Q.Q. Liu and C.J. Zhu, Global strong solutions of the $3$D compressible viscoelastic equations without structure assumptions, \textit{J. Differential Equations}, {\bf 450} (2026), Paper No. 113767, 21 pp.

        \bibitem{Ish}Y. Ishigaki, Diffusion wave phenomena and $L^p$ decay estimates of solutions of compressible viscoelastic system, \textit{J. Differential Equations}, {\bf 269} (2020), no.~12, 11195--11230.

        \bibitem{Ish3}Y. Ishigaki, Global existence of solutions of the compressible viscoelastic fluid around a parallel flow, \textit{J. Math. Fluid Mech.},  {\bf 20} (2018), no.~4, 2073--2104.

        \bibitem{Ish2}Y. Ishigaki, On $L^1$ estimates of solutions of compressible viscoelastic system, \textit{Discrete Contin. Dyn. Syst.}, {\bf 42} (2022), no.~4, 1835--1853.

        \bibitem{Ish_Kob}Y. Ishigaki and T. Kobayashi, Local energy decay of solutions to the linearized compressible viscoelastic system around motionless state in an exterior domain, \textit{J. Differential Equations}, {\bf 454} (2026), Paper No.~113933, 32 pp.

        \bibitem{Ish_Ueda}Y. Ishigaki and Y. Ueda, Stability of stationary solutions to outflow problem for compressible viscoelastic system in one dimensional half space, \textit{AIMS Math.}, {\bf 9} (2024), no.~11, 33215--33253.

        \bibitem{Jiang}S. Jiang, Global spherically symmetric solutions to the equations of a viscous polytropic ideal gas in an exterior domain, \textit{Comm. Math. Phys.}, {\bf 178} (1996), no.~2, 339--374.

        \bibitem{Matsumura}A. Matsumura, Large-time behavior of the spherically symmetric solutions of an isothermal model of compressible viscous gas, \textit{Transport Theory Statist. Phys.}, {\bf 21} (1992), no.~4-6, 579--592.

        \bibitem{Nakamura2}T. Nakamura and S. Nishibata, Large-time behavior of spherically symmetric flow of heat-conductive gas in a field of potential forces, \textit{Indiana Univ. Math. J.}, {\bf 57} (2008), no.~2, 1019--1054.

        \bibitem{Nakamura1}T. Nakamura, S. Nishibata and S. Yanagi, Large-time behavior of spherically symmetric solutions to an isentropic model of compressible viscous fluid in a field of potential forces, \textit{Math. Models Methods Appl. Sci.} {\bf 14} (2004), no.~12, 1849--1879.

        \bibitem{Nikolaev}V.B. Nikolaev, Global solvability of the equations of motion of a viscous gas with axial and spherical symmetry, \textit{Dinamika Sploshn. Sredy}, {\bf 162} (1983), no.~63, 136--141.

        \bibitem{Pan_Xu}X.H. Pan and J. Xu, Global existence and optimal decay estimates of the compressible viscoelastic flows in $L^p$ critical spaces, \textit{Discrete Contin. Dyn. Syst.}, {\bf 39} (2019), no.~4, 2021--2057.

        \bibitem{Qian}J.Z. Qian, Initial boundary value problems for the compressible viscoelastic fluid, \textit{J. Differential Equations}, {\bf 250} (2011), no.~2, 848--865.

        \bibitem{Qian_Zhang}J.Z. Qian and Z.F. Zhang, Global well-posedness for compressible viscoelastic fluids near equilibrium, \textit{Arch. Ration. Mech. Anal.}, {\bf 198} (2010), no.~3, 835--868.

        \bibitem{Yashima}H.F. Yashima and R. Benabidallah, \'Equation \`a{} sym\'etrie sph\'erique d'un gaz visqueux et calorif\`ere avec la surface libre, \textit{Ann. Mat. Pura Appl.}, {\bf 168} (1995), 75--117.

        \bibitem{Yashima2}H.F. Yashima and R. Benabidallah, Unicit\'e{} de la solution de l'\'equation monodimensionnelle ou \`a{} sym\'etrie sph\'erique d'un gaz visqueux et calorif\`ere, \textit{Rend. Circ. Mat. Palermo}, {\bf 42} (1993), no.~2, 195--218.

        \bibitem{Zhu}Y. Zhu, Global classical solutions of $3$D compressible viscoelastic system near equilibrium, \textit{Calc. Var. Partial Differential Equations}, {\bf 61} (2022), no.~1, Paper No. 21, 22 pp.
    \end{thebibliography}
\end{document}